%% file: paper.tex
\documentclass[10pt]{article}                       
\title{A geometric definition and classification of spherically symmetric spacetimes with applications to Birkhoff's theorem}
\author{Tuomas A. Tuukkanen\orcidlink{0009-0005-3285-3846}\\
        Department of Mathematics\\
        Princeton University\\
        Princeton, NJ 08544, USA\\
        \texttt{tt2176@math.princeton.edu}}
\date{\today}

\usepackage{basicmath_mods}                         
\input{packages}                                    
\input{commands}                                    

\begin{document}

\maketitle

\begin{abstract}
    Although spherical symmetry serves as an important simplifying assumption in general relativity, it seems difficult to find a geometric definition of a spherically symmetric spacetime in the literature. In this paper we prove that for any time-orientable simply connected Lorentzian manifold admitting an isometric $\mathrm{SO}(3)$-action, the metric can be written in the usual spherically symmetric form outside of the set of fixed points. Our proof is based on a diffeomorphism classification of non-compact simply connected $\mathrm{SO}(3)$-symmetric 4-manifolds, which seems to be a slight generalization of an earlier classification of closed manifolds and leads to a corresponding classification of $\mathrm{SO}(3)$-symmetric Lorentzian manifolds. As an application, we improve on Birkhoff's classical rigidity result for spherically symmetric vacuum spacetimes by proving that any simply connected $\mathrm{SO}(3)$-symmetric vacuum spacetime satisfying an additional technical assumption is globally isometric to a subset of one of the Schwarzschild spacetimes. Moreover, we prove that any orientable $\mathrm{SO}(3)$-symmetric vacuum spacetime with at most 2-dimensional orbits of the $\mathrm{SO}(3)$-action can be obtained from one of the Schwarzschild spacetimes by gluing and taking quotients. Finally, we formulate and prove a local version of Birkhoff's theorem in terms of Killing fields.
\end{abstract}

\tableofcontents

\input{main}


\phantomsection
\addcontentsline{toc}{section}{\numberline{}References}

\bibliographystyle{amsalpha}
\bibliography{references}

\end{document}

%% file: packages.tex
\usepackage{booktabs}
\usepackage{orcidlink}
\usetikzlibrary{positioning}

%% file: commands.tex
\theoremstyle{plain}
\newtheorem*{birkhofftheorem}{Birkhoff's theorem}

\theoremstyle{definition}
\newtheorem*{sphsymdef}{Definition (spherical symmetry)}

\theoremstyle{plain}
\newtheorem{conjecture}{Conjecture}
\crefname{conjecture}{conjecture}{conjectures}
\Crefname{conjecture}{Conjecture}{Conjectures}

\newcommand{\ag}{G}
\newcommand{\ala}{\mathfrak{g}}
\newcommand{\ael}{g}
\newcommand{\asg}{K}
\newcommand{\adsg}{\Gamma}
\newcommand{\id}{I}

\newcommand{\tetramanifold}{\mathscr{T}}
\newcommand{\octamanifold}{\mathscr{O}}
\newcommand{\icomanifold}{\mathscr{I}}

\newcommand{\acts}{\curvearrowright}
\newcommand{\am}{\mathcal{M}}
\newcommand{\ospace}{\mathcal{Q}}
\newcommand{\amprinc}{\am^{\text{princ}}}

\newcommand{\so}{\mathrm{SO}}
\newcommand{\oo}{\mathrm{O}}
\newcommand{\orb}{\mathcal{O}}
\newcommand{\pp}{\mathbb{P}}
\newcommand{\ball}{\mathbb{B}}

\newcommand{\lbundle}{\mathcal{L}}
\newcommand{\pbundle}{\mathcal{P}}

\newcommand{\sol}{\mathfrak{so}}
\newcommand{\ev}{\mathrm{ev}}
\newcommand{\kfields}{\operatorname{Kill}}
\newcommand{\skfields}{\mathfrak{g}}
\newcommand{\ialg}{\mathfrak{h}}
\newcommand{\kdist}{\mathcal{D}}
\newcommand{\locisorep}{\varrho}
\newcommand{\orbrep}{\varrho_{\mathrm{o}}}
\newcommand{\slicerep}{\varrho_{\mathrm{s}}}

\DeclareMathOperator{\img}{Im}

\newcommand{\identity}{\text{Id}}
\newcommand{\trivrep}{1}
\newcommand{\sgnrep}{\text{sgn}}

\newcommand{\basem}{\mathcal{B}}
\DeclareMathOperator{\aut}{Aut}
\DeclareMathOperator{\diff}{Diff}
\DeclareMathOperator{\adact}{Ad}
\DeclareMathOperator{\codim}{codim}
\DeclareMathOperator{\sect}{Sec}

\DeclareMathOperator{\isog}{Iso}
\DeclareMathOperator{\riccit}{Ric}
\newcommand{\ametric}{g}
\newcommand{\smetric}{g_{\sph^2}}
\newcommand{\smass}{M}
\newcommand{\sm}{\am_{\smass}}
\newcommand{\sg}{g_{\smass}}

\newcommand{\smp}{\widetilde{\am}_\smass}
\newcommand{\sgp}{\widetilde{g}_\smass}
\newcommand{\rpgm}{\widehat{\am}_\smass}
\newcommand{\rpgg}{\widehat{g}_\smass}

\newcommand{\hmass}{m}

\newcommand{\hodge}{{\star}}
\newcommand{\grad}{\nabla}

%% file: main.tex
\section{Introduction}
\label{sec:Introduction}
Spherically symmetric spacetimes play a special role in the theory of general relativity since any Einstein-matter system reduces to a PDE system in two variables under this symmetry assumption. On one hand, this simplification is often useful for finding examples of spacetimes exhibiting various phenomena, see e.g. \cite{Kehle_Extremal_2024}. On the other hand, this assumption is sometimes strong enough that one can prove general theorems concerning the entire class of spherically symmetric solutions to Einstein's equations, see e.g. \cite{Christodoulou_Instability_1999}. The earliest and perhaps the simplest such general result is a rigidity theorem for vacuum spacetimes usually attributed to Birkhoff \cite{Birkhoff_Relativity_1923}, which can be stated informally as follows.
\begin{birkhofftheorem}
Every spherically symmetric vacuum spacetime is locally isometric to a member of the Schwarzschild family of spacetimes.
\end{birkhofftheorem}

The purpose of this paper is to clarify the notion of spherical symmetry and to strengthen Birkhoff's theorem as stated above in two respects. Regarding the former, we strengthen the results of \cite{Schmidt_Isometry_1967} by showing that under simple topological assumptions, the existence of an isometric $\so(3)$-action implies that the metric can be written \emph{globally} in the usual spherically symmetric form outside of the set of fixed points. Regarding the latter, we first weaken the assumptions of the local version of Birkhoff's theorem relative to the existing treatments in the literature (see e.g. \cite[32.3]{Misner_Gravitation_1973} and \cite[Appendix B]{Hawking_Large_1973}) by showing that instead of assuming a group action with complete orbits, it is enough to assume that there exist killing fields satisfying the commutation relations of the Lie algebra $\sol(3)$. Second, assuming the existence of an isometric $\so(3)$-action, we prove that the local isometry in Birkhoff's theorem can be upgraded to a global isometry onto a subset of one of the Schwarzschild spacetimes.

As we will see below, such a global result is false without some topological assumptions on the manifold, and for this reason we assume the spacetime to be simply connected. Moreover, since the Schwarzschild spacetimes are geodesically incomplete, we will need a further technical assumption to rule out standard counter examples. In particular, the global result is true for the maximal globally hyperbolic development of simply connected spherically symmetric initial data. Moreover, we prove that if one replaces the topological assumption by mere orientability and non-existence of closed causal curves and weakens the assumption of spherical symmetry to mere existence of an isometric $\so(3)$-action with orbits of at most dimension 2, the global result remains true up to gluing and taking simple quotients of the Schwarzschild spacetimes.

The main ingredient in our proof is a diffeomorphism classification of all simply connected 4-dimensional manifolds that admit an effective $\so(3)$-action, which seems to be a new result when the manifold is not assumed to be compact. The rest of the introduction is dedicated to reviewing these topics, stating preliminary versions of our main results and explaining the organization of the paper. The reader who is interested in the global Birkhoff theorem but not in the classification of $\so(3)$-symmetric manifolds may read \Cref{ssec:Birkhoff_theorem}, skim through \Cref{thm:B,thm:C} and continue to \Cref{sec:A_lobal_version_of_Birkhoff's_theorem}. For the remainder of the paper, we use the terms \emph{spacetime} and \emph{Lorentzian manifold} interchangeably. In particular, a spacetime is not assumed to be time-orientable unless explicitly stated otherwise.

\subsection{Birkhoff's theorem}
\label{ssec:Birkhoff_theorem}
The main implication of Birkhoff's theorem in general relativity is that a spherically symmetric gravitational collapse emits no gravitational radiation that is visible to far-away observers. On the other hand, the theorem also implies that spherically symmetric vacuum spacetimes alone have trivial dynamics, and in order to study any interesting phenomena under the simplifying assumption of spherical symmetry, one needs to consider additional matter fields. Although the latter implication is essentially agnostic to the topological structure of the spacetime, one needs some sort of an assumption on asymptotic flatness, and thus topology, to even make sense of the former one.

However, Birkhoff's theorem, as proven in \cite{Birkhoff_Relativity_1923} or any subsequent reference such as \cite{Hawking_Large_1973,Misner_Gravitation_1973}, is a local result. One starts with a spacetime $(\am,\ametric)$ such that $\am$ is diffeomorphic to $U \times \sph^2$ and the metric takes the spherically symmetric form $g = g_U + r^2 \smetric$, where $U \sub \R^2$ is an open subset, $g_U$ is a Lorentzian metric on $U$ and $\smetric$ is the round metric on the unit sphere, and it then follows that every point in $\am$ has a spherically symmetric neighborhood that is isometric to an open submanifold of a Schwarzschild spacetime. Although named after Birkhoff, the result was first considered by Jebsen in \cite{Jebsen_Uber_1921} and independently proven by several authors, as recounted in \cite{Johansen_Discovery_2005}. Moreover, the local result has been generalized to various symmetries and matter models involving an electromagnetic field \cite{Maciel_Revisiting_2018}, the most general version being \cite{Bona_proof_1988}.

As our first result, we weaken the assumptions of the local version of Birkhoff's theorem.
\begin{introtheorem}
    \label{thm:A1}
Suppose that $(\am, \ametric)$ is a 4-dimensional vacuum spacetime, i.e., $\riccit(\ametric)=0$. If the Lie algebra $\kfields(\am)$ of Killing fields of $(\am,\ametric)$ contains a subalgebra isomorphic to $\sol(3)$, and at every point of $\am$ the dimension of the span of this subalgebra is at most two, then $(\am,\ametric)$ is locally isometric to one of the Schwarzschild spacetimes $(\sm,\sg)$ for some $\smass \in \R$. (\Cref{thm:Birkhoff_local_Lie_algebra})
\end{introtheorem}
In principle, the proof of \Cref{thm:A1} is largely independent of the methods of the rest of the paper, but the most natural proof proceeds by translating some of the group theoretic methods in \Cref{sec:Local_orbit_structure_of_SO(3)-actions} to the setting of Killing fields. For this reason, we postpone the proof of \Cref{thm:A1} to \Cref{sec:Local_version_of_Birkhoffs_theorem} at the end of the paper. In particular, \Cref{thm:A1} allows for $\so(3)$-actions with $\R \pp^2$-orbits and spacetimes where the flow of the Killing fields is incomplete. It should be noted that the conclusion of \Cref{thm:A1} is somewhat weaker than that of the usual version of Birkhoff's theorem in that the latter does in fact give a spherically symmetric neighborhood of each point of the manifold that is isometric to a subset of a Schwarzschild spacetime.

\begin{figure}[h!]
    \centering
    \hspace{0cm}
    \input{figs/RP3-geon_inkscape.tex}
    \caption{Gluing of the black hole region $\mathscr{B}_\smass$ to form a Schwarzschild cosmology (left) and the $\R\pp^3$ geon spacetime (right). The line in the diagram of the $\R \pp^3$ geon corresponding to $\set{R=0}$ in the Kruskal coordinates (see already \Cref{ssec:simply_connected_vacuum_spacetimes}) has the topology $\R \times \R\pp^2$ and the line corresponding to $\set{T=0}$ has the topology $\R\pp^3\setminus \set{p}$, hence the name.}
    \label{fig:Schwarzschild_cosmology_and_RP3_geon}
\end{figure}
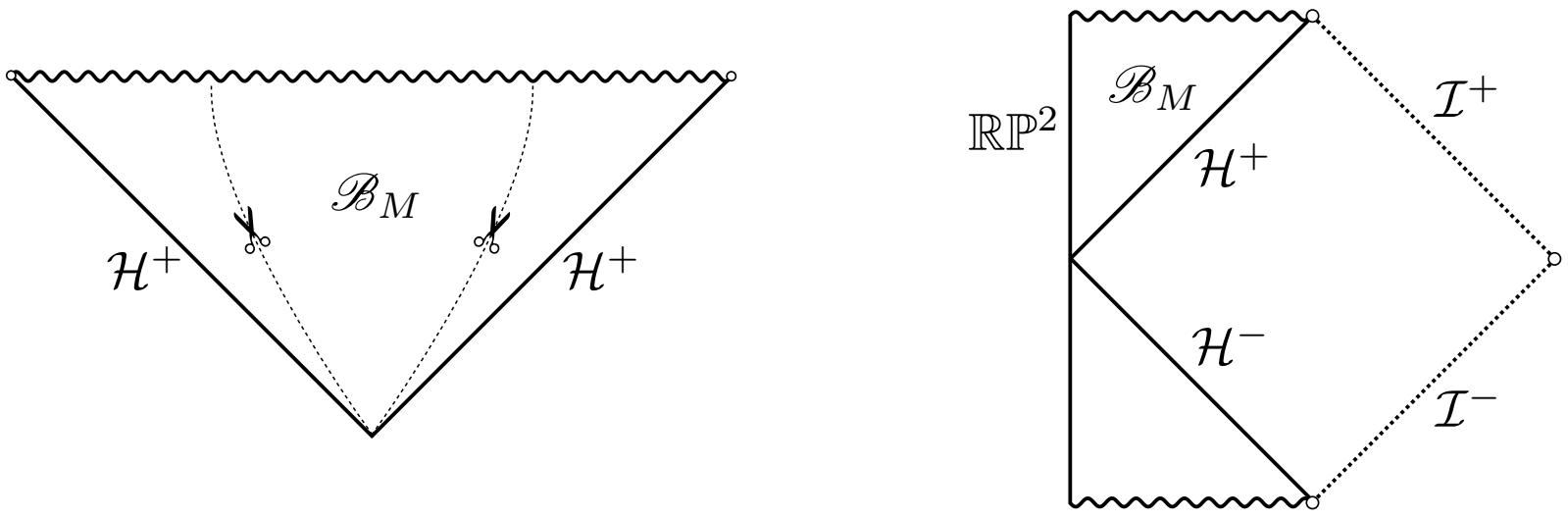

Before stating the preliminary version of our global theorem, we introduce a number of spacetimes that serve as counter examples to a global Birkhoff theorem without topological assumptions and as building blocks of our main theorem. To obtain an honest counter example, denote by $(\mathscr{B}_\smass,\sg)$ the black hole region of a Schwarzschild spacetime with a positive mass parameter $\smass > 0$ and let $(t,r,\theta, \varphi)$ be the usual Schwarzschild coordinates (for the definition of these spacetimes, see already \Cref{ssec:simply_connected_vacuum_spacetimes}). The coordinate vector field $\del_t$ is a spacelike Killing field, and the map $n \mapsto \big( (t,r,\theta,\varphi) \mapsto (t+n t_0,r,\theta, \varphi) \big)$ defines an isometric free action of the group $\Z$ on $\mathscr{B}_\smass$ for any $t_0 > 0$. The quotient space $(\mathscr{B}_\smass,\sg)/\Z$ is a spherically symmetric vacuum spacetime called a \emph{Schwarzschild cosmology} with the non-simply connected topology $\R\times \sph^1 \times \sph^2$. Alternatively, one can think of the construction as cutting open the Penrose diagram of $(\mathscr{B}_\smass,\sg)$ along curves of constant $t$-coordinate and gluing the edges together by the identity map on the spheres, see \Cref{fig:Schwarzschild_cosmology_and_RP3_geon}.

If one weakens the assumption of spherical symmetry to the existence of an effective isometric $\so(3)$-action, one can produce vacuum spacetimes where the orbits of the action are no longer $\sph^2$. The simplest such example is obtained from the $\Z_2$-action of the antipodal map $A \colon \sph^2 \to \sph^2$ on the symmetry spheres of one of the Schwarzschild spacetimes $(\sm,\sg)$ with $\smass > 0$ and topology $\R^2 \times \sph^2$. The resulting quotient space $(\sm,\sg)/\Z_2$ is a vacuum spacetime with topology $\R^2 \times \R\pp^2$, called the \emph{$\R\pp^2$ Schwarzschild}. A similar construction can also be carried out for any $\smass \in \R$ after removing the fixed points of the $\so(3)$-action.

Perhaps a more interesting example is the \emph{$\R\pp^3$ geon} spacetime constructed as follows. Let $(\sm,\sg)$ be the maximally extended Schwarzschild spacetime with $\smass > 0$ and consider the Kruskal coordinates $(T,R,\omega)$, where $\omega \in \sph^2$ (see already \Cref{ssec:notes_on_the_non-simply_connected_case}). The $\Z_2$-action on $\sm$ defined by $(T,R,\omega) \mapsto (T,-R,A \omega)$ gives a quotient space $(\sm,\sg)/\Z_2$ where every orbit of a point at $R \neq 0$ is the sphere $\sph^2$, but every orbit of a point at $R=0$ is the projective space $\R\pp^2$, see \Cref{fig:Schwarzschild_cosmology_and_RP3_geon}. The $\R\pp^3$ geon spacetimes were first introduced in \cite{Sorkin_Introduction_1986}, and they are of some interest in the study of thermal properties of black holes in the framework of semiclassical gravity \cite{Louko_Geon_2010}. Moreover, these spacetimes serve as the simplest nontrivial illustration of the topological censorship theorem \cite{Friedman_Topological_1993,Galloway_Topology_1995}, which says that on asymptotically flat spacetimes, any nontrivial topology must be hidden behind an event horizon in the sense that the domain of outer communications is simply connected. For more examples of non-simply connected vacuum spacetimes with an $\so(3)$ symmetry and for more information on the examples we introduced, we refer the reader to \cite{Schleich_2009_What,Chamblin_Nucleating_1997}.

\begin{figure}[h!]
    \centering
    \hspace{0cm}
    \input{figs/failure_of_injectivity_inkscape.tex}
    \caption{Construction of the spacetime $\am_\gamma$. The regions in $\am_\gamma$ with darker shading map onto each other in $\sm$, so $\am_\gamma$ is not isometric to an open subset of $\sm$.}
    \label{fig:failure_of_injectivity}
\end{figure}
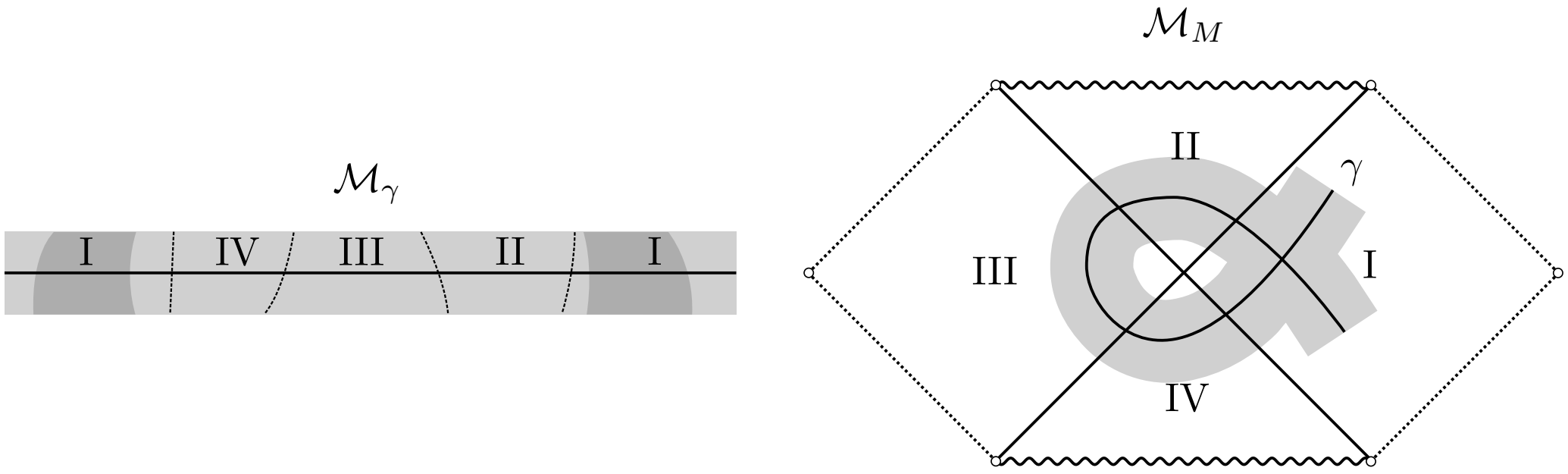

In addition to purely topological obstructions, there is an obstruction that can be thought of as arising from the geodesic incompleteness of the manifolds $\sm$ and subsets thereof. The phenomenon is perhaps best illustrated by the following example, see \Cref{fig:failure_of_injectivity}. Consider a self-intersecting smooth curve $\gamma \colon (0,1) \to \sm/\so(3)$ in the orbit space of one of the Schwarzschild spacetimes $\sm$ for $\smass > 0$ and choose a tubular neighborhood $U$ of $\gamma$ covered by Fermi coordinates in a domain $(0,1) \times I$ for some interval $I$. The neighborhood $U \times \sph^2$ is then an open subset of $\sm$, and pulling the metric back to $(0,1) \times I \times \sph^2$ by the coordinate map gives a manifold $(\am_\gamma, \ametric_\gamma)$ that is locally isometric to $(\sm, \sg)$ but not isometric to a subset thereof.

In order to rule out counter examples like $(\am_\gamma, \ametric_\gamma)$ above, we introduce a further assumption that we call the \emph{Curve condition} (see already \Cref{def:Curve_condition} for the precise statement), which is analogous to the simple observation that in each of the four regions of $\sm$ for $\smass>0$, the integrals of the 1-form $dt = \pare{1-\frac{2\smass}{r}}^{-1} \hodge dr$ are non-vanishing along any path between two distinct points with the same value of the area-radius $r$. 

A preliminary version of our main result can be stated as follows.

\begin{introtheorem}
    \label{thm:A}
    Suppose that $(\am, \ametric)$ is a simply connected 4-dimensional $\so(3)$-symmetric vacuum spacetime, i.e., $\so(3) \leq \isog(\am)$ and $\riccit(\ametric)=0$. Moreover, assume that one of the following conditions holds.
    \begin{itemize}
        \item The spacetime $(\am,\ametric)$ is time-orientable.
        \item The spacetime $(\am, \ametric)$ contains no closed causal curves.
        \item The orbits of the action $\so(3) \acts \am$ are at most 2-dimensional.
    \end{itemize}
    If $(\am,\ametric)$ satisfies the curve condition and a further mild technical assumption holds, then $(\am,\ametric)$ is an open submanifold of one of the Schwarzschild spacetimes $(\sm,\sg)$ for some $\smass \in \R$. (\Cref{thm:Birkhoff_global_no_restriction}) 

    Moreover, if $\am$ is assumed to be merely orientable or time-orientable, there are no closed causal curves and the orbits are at most 2-dimensional, then under additional assumptions analogous to the simply connected case, $(\am,\ametric)$ is isometric to the spacetime obtained by identifying curves in the Penrose diagram of one of the Schwarzschild spacetimes, $\R\pp^2$ Schwarzschild spacetimes or the $\R\pp^3$ geon spacetimes. (\Cref{thm:Birkhoff_global_non-simpy_connected})
\end{introtheorem}

We prove \Cref{thm:A} in \Cref{sec:A_lobal_version_of_Birkhoff's_theorem} by first invoking an analytic continuation argument that is similar to the standard proof of the Killing-Hopf theorem on Riemannian manifolds of constant curvature. The analytic continuation yields a smooth map $\phi \colon \am \to \sm$ that is a local isometry, but unlike in the case of complete Riemannian manifolds, the injectivity of $\phi$ requires further assumptions. The main ingredients are \Cref{thm:B} below and the well-known local version of Birkhoff's theorem.

Much of the technicality in the assumptions of \Cref{thm:A} is due to the incompleteness of the manifold $\am$, but it turns out that the result along with its proof can be greatly simplified if one assumes the manifold to be globally hyperbolic. This also allows us to remove any further assumptions on the $\so(3)$-orbits since a globally hyperbolic manifold contains no closed causal curves.

\begin{introtheorem}
    \label{thm:A3}
    Suppose that $(\am, \ametric)$ is a globally hyperbolic simply connected 4-dimensional $\so(3)$-symmetric vacuum spacetime, i.e., $\so(3) \leq \isog(\am)$ and $\riccit(\ametric)=0$. Then $(\am,\ametric)$ is an open submanifold of one of the Schwarzschild spacetimes $(\sm,\sg)$ for some $\smass \in \R$. (\Cref{thm:Birkhoff_global_globally_hyperbolic})
\end{introtheorem}

We prove \Cref{thm:A3} in \Cref{sec:A_lobal_version_of_Birkhoff's_theorem} as a corollary of the analytic continuation argument used in the proof of \Cref{thm:A}. It should be noted that it is only in \Cref{thm:A3} where we need the full strength of \Cref{thm:B} below.

Moreover, in \Cref{cor:Birkhoff_global_proper_map} we show that the conclusion of \Cref{thm:A} remains true if instead of the Curve condition, one assumes that the local isometry $\phi \colon \am \to \sm$ above is a proper map onto its domain. This result is perhaps of some interest, but it suffers from the flaw that its assumptions are not formulated directly in terms of the spacetime manifold.

Finally, we remark that if the orbits of $\so(3) \acts \am$ are 3-dimensional, then $\am$ is a cosmological vacuum spacetime in the sense that $\am$ is diffeomorphic to $\R \times \Sigma$, where $\Sigma$ is a compact 3-manifold. For an example of such a spacetime, one can construct a spatially homogeneous cosmology of Bianchi type IX with symmetry group $\so(3) \approx \R\pp^3$, see e.g. \cite[Chapter 7.2]{Wald_General_1984}

\subsection{Spherically symmetric spacetimes}

In order to prove \Cref{thm:A,thm:A3}, we find it helpful to slightly clarify the notion of a spherically symmetric spacetime. The definition we adopt is the following.

\begin{sphsymdef}
    A smooth manifold $\am$ is spherically symmetric if there exists an effective smooth action $\so(3) \acts \am$ such that the orbits are diffeomorphic to the sphere $\sph^2$ or a point $\set{p}$. If there exists a Lorentzian metric $\ametric$ on $\am$, the spacetime $(\am,\ametric)$ is spherically symmetric if the action $\so(3) \acts \am$ is isometric, i.e., $\so(3) \leq \isog(\am)$.
\end{sphsymdef}

If we drop the assumption of the orbits being diffeomorphic to $\sph^2$, we say that the manifold $\am$ and the spacetime $(\am,\ametric)$ are $\so(3)$-symmetric. In practice, however, the definition of a spherically symmetric spacetime is usually taken to consist of two or more of the following assumptions.

\begin{itemize}
    \item The set $\Gamma \sub \am$ of fixed points of the action $\so(3) \acts \am$ is a 1-dimensional submanifold with some prescribed properties, such as being totally geodesic.
    \item The submanifold $\am \setminus \Gamma$ is diffeomorphic to $\sph^2 \times \ospace$, where $\ospace \sub \R^2$ is an open submanifold.
    \item The orbits $\sph^2$ are spacelike.
    \item The metric takes the form $g_\ospace + r^2 \smetric$ on $\am \setminus \Gamma$, where $\smetric$ is the round metric on the unit sphere $\sph^2$ and $g_\ospace$ is a Lorentzian metric on $\ospace$.
\end{itemize}

That these assumptions are in fact consequences of our definition is the main content of the following more general theorem.
\setcounter{introtheorem}{1}
\renewcommand{\theintrotheorem}{\Alph{introtheorem}}
\begin{introtheorem}
    \label{thm:B}
    Suppose that $(\am, \ametric)$ is a simply connected Lorentzian 4-manifold with an effective smooth action $\so (3) \acts \am$. If the set $\Gamma$ of fixed points is empty, then $\am$ is diffeomorphic to $\R^2 \times \sph^2$ or a vector bundle $\lbundle$ over $\sph^2$. Moreover, the manifold $\lbundle$ does not admit a time-orientable $\so(3)$-invariant Lorentzian metric or an $\so(3)$-invariant Lorentzian metric without closed causal curves.

    If $\Gamma$ is non-empty, then up to a smooth equivariant embedding preserving the orientation of $\Gamma$, the number of connected components of $\Gamma$ is at most two. If $\Gamma$ has one connected component, $\am$ is diffeomorphic to $\R^4$, and if $\Gamma$ has two connected components, $\am$ is diffeomorphic to $\R \times \sph^3$.

    Let $\ospace$ denote the orbit space of the action $\so(3) \acts \am$, which is a manifold with boundary. If $\am$ is not the manifold $\lbundle$ and the action $\so(3) \acts \am$ is isometric, the metric $\ametric$ on $\am \setminus \Gamma$ can be written in a corresponding warped product form
    \begin{align*}
        g = g_{\ospace} + r^2 \smetric,
    \end{align*}
    where $\smetric$ is the round metric on the unit sphere $\sph^2$, $g_{\ospace}$ is a Lorentzian metric on $\interior(\ospace)$, and $r \colon \interior(\ospace) \to \R_{>0}$ is a smooth function with a continuous extension to $\ospace$ such that $\set{p \in \ospace \mid r(p) = 0} = \del \ospace$, where $\del \ospace$ is the manifold boundary of $\ospace$ and $\interior(\ospace)$ is the manifold interior. Moreover, each connected component of $\Gamma$ is a geodesic.
\end{introtheorem}

More precisely, we mean that the manifold $\am$ can be equivariantly embedded into a manifold where the set of fixed points has at most two connected components in such a way that the orientation of $\Gamma$ is preserved. With a little more work, this embedding can also be made isometric. This added complication is necessary to rule out counter examples such as the manifolds obtained by removing $\so(3)$-invariant neighborhoods of fixed points from the Minkowski spacetime.

\Cref{thm:B} is proven as \Cref{thm:Lorentzian_classification} below, and it follows almost immediately as a consequence of \Cref{thm:C} below. A local version of \Cref{thm:B} can be traced back to \cite{Schmidt_Isometry_1967}, and our notation is inspired by \cite{Christodoulou_Bounded_1993}, which more or less contains the statement of the last part of \Cref{thm:B}. Instead of trying to extend the argument of \cite{Schmidt_Isometry_1967} using the exponential map to the whole manifold, we start by using a purely topological argument to show that, away from fixed points of the action, the manifold is a trivial sphere bundle.

\subsection{4-manifolds with $\so(3)$-actions}

The main ingredient of this paper is the following equivariant diffeomorphism classification of simply connected $\so(3)$-symmetric manifolds, which we prove in slightly more generality than needed for \Cref{thm:A}.
\begin{introtheorem}
    \label{thm:C}
    Let $\am$ be a smooth simply connected 4-manifold such that there exists a smooth effective action $\so(3) \acts \am$. Depending on the maximal and minimal dimension of the orbits, precisely one of the following alternatives holds.
    \begin{itemize}
        \item If every orbit is 2-dimensional, then $\am$ is diffeomorphic to $\R^2 \times \sph^2$, $\sph^2 \times \sph^2$ or $\sph^3 \times_{\sph^1} \sph^2$, where $\sph^3 \times_{\sph^1} \sph^2$ is the unique nontrivial $\sph^2$-bundle over $\sph^2$. (\Cref{thm:smooth_cohomogeneity-2_classification_no_fixed_points})
        \item If the orbits are at most 2-dimensional and the set $\Gamma \sub \am$ of fixed points is non-empty, then $\am$ is equivariantly diffeomorphic to $\sph^4$ if $\am$ is compact and $\am$ embeds equivariantly into $\R^4$ if $\am$ is non-compact. Moreover, if the embedding is assumed to preserve the orientation of $\Gamma$, then $\am$ embeds equivariantly to precisely one of $\R^4$ and $\R \times \sph^3$. (\Cref{thm:smooth_cohomogeneity-2_classification_fixed_points})
        \item If there are 3-dimensional orbits, then there is one orbit diffeomorphic to $\sph^2$ if $\am$ is non-compact and two orbits diffeomorphic to either $\sph^2$ or $\R\pp^2$ if $\am$ is compact, and the rest of the orbits are lens spaces. (\Cref{thm:smooth_cohomogeneity-1_classification})
    \end{itemize}
\end{introtheorem}

The proof of \Cref{thm:C} involves standard tools from a field of mathematics that is usually called \emph{the theory of transformation groups}, see e.g. \cite{Bredon_Introduction_1972}. We give a detailed introduction to the necessary concepts and results in \Cref{ssec:Lie_group_actions_on_manifolds}, but we mention already that the basic idea is that a simple consequence of Mostow's slice theorem \cite{Mostow_Equivariant_1957} allows one to locally reduce the action $\so(3) \acts \am$ to a linear representation of the group $\so(3)$. The question of which of these local actions can be glued together under the assumption of simple connectedness then becomes a purely topological issue.

Classification theorems for 4-manifolds with a Lie group action have a long history, starting with the case where the orbit space is 1-dimensional \cite{Mosert_Compact_1957,Parker_4-dimensional_1986} and the case where the group is Abelian \cite{Orlik_Actions_1968,Orlik_Actions_1970,Orlik_Actions_1974,Fintushel_Circle_1977,Fintushel_Classification_1978,Melvin_4-manifolds_1981}. The case of $\so(3)$ acting on a 4-manifold was largely solved in \cite{Melvin_4-Manifolds_1986} as an intermediate result in the classification of all orientable compact 4-manifolds admitting an effective action of a non-Abelian compact Lie group. However, the focus of \cite{Melvin_4-Manifolds_1986} is on the compact case due to the analogy between compact 4-manifolds with Lie group actions and Thurston's eight geometries, that seemed promising before the seminal papers of Freedman \cite{Freedman_Topology_82} and Donaldson \cite{Donaldson_application_83} showed that the topological and smooth classifications in dimension 4 are vastly different. For more information on 4-manifolds admitting group actions, we refer the reader to the review \cite{Edmonds_Survey_2016} and to the recent \cite{Jang_Circle_2026} in the Abelian case.

\Cref{thm:C} is simpler than the results of \cite{Melvin_4-Manifolds_1986} in that we only consider simply connected manifolds, but more general in that we do not assume our manifolds to be compact. As a result, our proof requires less topological machinery. In order to keep the paper self-contained, we reproduce some of the results in \cite{Melvin_4-Manifolds_1986} for compact manifolds, but for the complete diffeomorphism classification in the compact case we refer the reader to \cite{Melvin_4-Manifolds_1986}.

\subsection{Generalizations and future directions}
\label{ssec:Generalizations_and_future_directions}
\Cref{thm:A1,thm:A,thm:A3} have natural generalizations to the situation where one allows a nonvanishing electromagnetic field. Instead of assuming $\riccit(g) = 0$, one considers an additional 2-form $F$ representing the electromagnetic field and assumes that $(\am,\ametric, F)$ satisfies the Einstein-Maxwell equations
\begin{align*}
    &R_{\mu \nu} -\frac{1}{2}Rg_{\mu \nu} = 2T^{\mathrm{EM}}_{\mu \nu}[F] \\
    &\nabla^\mu F_{\mu \nu} = 0 \\
    &\nabla_{[\al}F_{\mu \nu]} = 0,
\end{align*}
where the electromagnetic energy-momentum tensor $T^{\mathrm{EM}}[F]$ is defined as
\begin{align*}
    T^{\mathrm{EM}}_{\mu \nu}[F] = \ametric^{\al \be} F_{\al \nu} F_{\be \mu} - \frac{1}{4} F^{\al \be} F_{\al \be} g_{\mu \nu}.
\end{align*}
If in addition to the Schwarzschild spacetimes $(\sm,\sg)$ one allows the Reissner-Nordström spacetimes and the Bertotti-Robinson spacetime \cite{Bertotti_Uniform_1959,Robinson_Solution_1959}, the conclusions of \Cref{thm:A1,thm:A,thm:A3} remain true with one exception. Namely, the area-radius $r$ of the Bertotti-Robinson spacetime is constant, so the curve condition is no longer enough to ensure global isometry in that case. To prove this generalization, one can proceed exactly as in the proofs of \Cref{thm:A1,thm:A,thm:A3} with the exception that one needs to slightly modify the definition of the Hawking mass in the proof of the classical Birkhoff theorem (\Cref{thm:Birkhoff_global} below) to account for the electromagnetic field, see e.g. \cite[Section 3.4]{Dafermos_ETH_2013}.

The generalization to the case of a non-zero cosmological constant is also straight forward and proceeds along similar lines.

Moreover, one can consider the generalization of Birkhoff's theorem to the $n+1$-dimensional $\so(n-1)$-symmetric Schwarzschild-Tangherlini spacetimes \cite{Tangherlini_1963_Schwarzshild}, which we denote by $(\sm^{n+1},\sg)$.
\begin{conjecture}
    \label{conj:Schwarzschild-Tangherlini}
    Suppose that $(\am, \ametric)$ is a simply connected $n+1$-dimensional $\so(n-1)$-symmetric vacuum spacetime, i.e., $\so(n-1) \leq \isog(\am)$ and $\riccit(\ametric)=0$. If the orbits of the action $\so(3) \acts \am$ are at most $n-2$-dimensional, $(\am,\ametric)$ satisfies an analogue of the curve condition, and the analogue of the assumption of \Cref{thm:Birkhoff_global_no_restriction} below holds, then $(\am,\ametric)$ is an open submanifold of one of the Schwarzschild-Tangherlini spacetimes $(\sm^{n+1},\sg)$ for some $\smass \in \R$.
\end{conjecture}
It seems plausible that one could approach the proof of \Cref{conj:Schwarzschild-Tangherlini} along the lines of the proof of \Cref{thm:A}, but in order to keep the presentation relatively simple, we do not pursue this direction here. The main difficulty in generalizing the result to higher dimensions is that the subgroup structure of $\so(n)$ gets more complicated as $n$ grows and the casework needed to prove the analogue of \Cref{thm:C} becomes more tedious.

Finally, we remark that for $\smass \neq 0$, the class of curves in the relevant Penrose diagrams that are admissible to gluing in \Cref{thm:A} seems constrained enough that one could attempt a more explicit classification of all the possible counter examples to a global Birkhoff theorem without topological assumptions. On the other hand, the case of $\smass = 0$ is more complicated since the symmetry group $\so(1,1)$ of the orbit space is rather large. The work on compact flat spacetimes goes back to \cite{Auslander_Flat_1959}, and it was observed in \cite{Margulis_Complete_1987} that in the $2+1$-dimensional case, the Euclidean picture of Bieberbach's theorems no longer holds since there exists a flat spacetime whose fundamental group is a non-commutative free group. Finally, the $2+1$-dimensional globally hyperbolic flat spacetimes were classified in \cite{Mess_Lorentz_2007}. The $1+1$-dimensional case seems to be easier, but we leave such considerations to future work.

\subsection{Acknowledgements}
I would like to thank my advisor Mihalis Dafermos for helpful comments and suggestions on the manuscript. I would also like to thank Onyx Gautam for pointing out a critical mistake in an earlier version of \Cref{thm:A} and for helpful discussions on the methods of \Cref{sec:Local_version_of_Birkhoffs_theorem}. Finally, I am grateful to Ryan Unger for insightful questions and to Benedikt Miethke for helpful comments on parts of an earlier version of the manuscript.

\section{Local orbit structure of $\so(3)$-actions}
\label{sec:Local_orbit_structure_of_SO(3)-actions}
The goal of this section is to organize all of the local information one can obtain from an effective $\so(3)$-action on a 4-manifold and to review some general facts about Lie group actions on manifolds. \Cref{ssec:Lie_group_actions_on_manifolds} serves as an introduction to the results from the theory of transformation groups that form the heart of the proof of \Cref{thm:C} in \Cref{sec:Classification_of_simply_connected_4-manifolds}. The standard reference for this material is \cite{Bredon_Introduction_1972}, but everything that we need can be found in many textbooks on Lie groups, such as \cite[Chapter 2]{Duistermaat_Lie_1999}. We continue in \Cref{ssec:Local_classification_of_SO(3)-actions} by applying the results of \Cref{ssec:Lie_group_actions_on_manifolds} to provide a complete local classification of the orbit structures of $\so(3)$-actions on 4-manifolds. The reader familiar with this material can safely skim over the tables in \Cref{ssec:Local_classification_of_SO(3)-actions} and proceed to \Cref{sec:Classification_of_simply_connected_4-manifolds}. For the remainder of the paper, $X \approx Y$ means that $X$ is diffeomorphic to $Y$ whenever $X$ and $Y$ are smooth manifolds.

\subsection{Lie group actions on manifolds}
\label{ssec:Lie_group_actions_on_manifolds}
For the remainder of the section, we assume that $\ag$ is a compact Lie group acting smoothly on a connected smooth manifold $\am$, and we denote this action by $\ag \acts \am$. We are only interested in the case where $\ag = \so(3)$, but for the clarity of the presentation, we consider a general $\ag$. The assumption on the $C^\infty$ smoothness of both $\am$ and the action is clearly unnecessary and only serves to simplify the presentation. We think of the group $\ag$ as given, and the goal is to understand the topological structure of the manifold $\am$, of which very little is assumed.

For every $p \in \am$, we denote the action of $\ael \in \ag$ on $p$ by $\ael \cdot p$ and the orbit of $p$ by $\orb_p$, i.e., $\orb_p = \set{\ael \cdot p \mid \ael \in \ag}$. If we denote by $\ag_p = \set{\ael \in \ag \mid \ael \cdot p = p}$ the isotropy group of $p$, it follows that $\orb_p$ is a submanifold of $\am$ diffeomorphic to $\ag/\ag_p$, where $\ag/\ag_p$ is the quotient of $\ag$ by the multiplicative action of the closed Lie subgroup $\ag_p \leq \ag$. The identity element of $\ag$ is denoted by $\id$.

In order to understand the topological properties of the manifold $\am$, it is useful to study the structure of the orbit space $\ospace =  \am / \ag$. Since the group $\ag$ is compact, the orbit space $ \ospace$ is a Hausdorff topological space when equipped with the natural quotient topology, but in general it is not a manifold. However, if the action $\ag \acts \am$ is free, i.e., $\ag_p = \set{\id} $ for every $p \in \am$, every orbit is diffeomorphic to $\ag$ and it follows from Frobenius' theorem that the orbits foliate $\am$ and $\ospace$ is a smooth manifold with $\dim(\ospace) = \dim(\am) - \dim(\ag)$.

At the other extreme, if $\ag_p = \ag$ for some $p \in \am$, i.e., $p$ is a fixed point, we have
\begin{theorem}[Bochner's linearization theorem]
    \label{thm:Bochner_Linearization}
    Suppose that $p \in \am$ is a fixed point of the action $\ag \acts \am$ and $\dim(\am) = n$. There exists a neighborhood $U$ of $p$ such that $\ael \cdot q \in U$ for every $\ael \in \ag$ and $q \in U$. Moreover, there exists a diffeomorphism $\Phi \colon U \to \ball^n$ from $U$ to a ball in $\R^n$ and a smooth action $\rho \colon \ag \to \aut(\R^n)$ of $\ag$ by orthogonal linear transformations such that
    \begin{align*}
        \Phi (\ael \cdot q) = \rho(\ael) \Phi(q)
    \end{align*}
    for every $\ael \in \ag$ and $q \in \am$, where $\rho(\ael) \in \oo(n)$ is a linear transformation acting on $\Phi(q) \in \R^n$. 
\end{theorem}
\begin{proof}
    See e.g. \cite[Chapter 2.2]{Duistermaat_Lie_1999}.
\end{proof}
We say that the neighborhood $U$ in \Cref{thm:Bochner_Linearization} is $\ag$-\textit{invariant} and the map $\Phi$ is $\ag$-\textit{equivariant}. Moreover, we say that the action $\ag \acts \am$ restricted to $U$ is \textit{equivalent} to the action $\rho$ on $\ball^n$.

In other words, the possible orbit structures of $\ag \acts \am$ near fixed points, and thus the possible local structures of the orbit space $\ospace$, can be classified by listing all the representations of $\ag$ of dimension $\dim(\am)$, all of which are completely reducible since the group $\ag$ is compact. The same is true for nontrivial isotropy groups $\set{I} < \ag_p < \ag$, but to formulate the analogue of \Cref{thm:Bochner_Linearization}, we need to introduce some further terminology. Suppose that $A \colon \asg \to \diff(X)$ is a smooth action of a subgroup $\asg < \ag$ on a smooth manifold $X$ and consider the action of $\asg$ on $\ag \times X$ by right multiplication on $\ag$ and by $A$ on $X$. The action is free, so the resulting quotient space, which we denote by $\ag \times_\asg X$, is a smooth manifold. Moreover, $\ag \times_\asg X$ is a fiber bundle over $\ag/\asg$ with fiber $X$. The usual terminology is that $X \hookrightarrow \ag \times_\asg X \to \ag/\asg$ is the fiber bundle \textit{associated} to the principal bundle $\asg \hookrightarrow \ag \to \ag/\asg$.

\begin{theorem}[equivariant tube theorem]
    \label{thm:Tube_Theorem}
    For every $p \in \am$, there exists a $\ag$-invariant neighborhood $U$ of the orbit $\orb_p$ and a representation $\rho$ of the subgroup $\ag_p$ of dimension $n = \dim(\am) - \dim(\orb_p)$ such that the restriction of the action $\ag \acts \am$ to $U$ is equivalent to the action of $\ag$ on $\ag \times_{\ag_p} \ball^n$ by left multiplication on the first factor, where the associated bundle $\ag \times_\asg \ball^n$ is constructed by letting $\ag_p$ act by $\rho$ on $\ball^n$.
\end{theorem}
\begin{proof}
    See e.g. \cite[Theorem 2.4.1]{Duistermaat_Lie_1999}.
\end{proof}

\Cref{thm:Bochner_Linearization} and \Cref{thm:Tube_Theorem} (of which \Cref{thm:Bochner_Linearization} is a special case) give a complete classification of the possible local orbit structures of the action, but it remains to determine which of these local orbit structures can actually coexist under the given action. The precise answer of course depends on both $\ag$ and $\am$, but it turns out that for any action, \enquote{most} of the orbits must be diffeomorphic to each other. In order to formulate a precise statement, we introduce some further standard concepts.

\begin{samepage}
\begin{definition}
    \label{def:orbit_types}
   Let $p$ and $q$ be points in $\am$. We say that the corresponding orbits $\orb_p$ and $\orb_q$ are
   \begin{enumerate}
    \item of the same \textit{local action type} if there exists a $\ag$-equivariant diffeomorphism between $\ag$-invariant neighborhoods of $\orb_p$ and $\orb_q$.
    \item of the same \textit{orbit type} if there exists a $\ag$-equivariant bijection between $\orb_p$ and $\orb_q$.
    \item of the same \textit{infinitesimal type} if there exists an element $\ael \in \ag$ such that $\adact_\ael (T_p \orb_p) = T_q \orb_q$, where $T_p \orb_p = \ala_p$ (resp. $T_q \orb_q = \ala_q$) is the Lie algebra of the isotropy group $\ag_p$ (resp. $\ag_q$) and $\adact_\ael \colon \ala\to \ala$ is the adjoint action of the group $\ag$ on its Lie algebra $\ala$.
   \end{enumerate}
\end{definition}
\end{samepage}

Each of these relations is an equivalence, and the corresponding partitions are comparable. From the coarsest to the finest, the order is
\begin{align}
    \text{infinitesimal type} \preceq \text{orbit type} \preceq \text{local action type}.
\end{align}
We extend the terminology in \Cref{def:orbit_types} to call the equivalence classes in these partitions the local action types (resp. orbit types and infinitesimal types) of the action $\ag \acts \am$. It is clear that orbits with the same infinitesimal type have the same dimension, and orbits $\orb_p$ and $\orb_q$ have the same orbit type if and only if $\ag_p$ and $\ag_q$ are conjugate. Moreover, for each $p \in \am$, the action of the isotropy group $\ag_p$ defines a representation of $\ag_p$ on $T_p\am$. We call this representation the \emph{isotropy representation} of $\ag_p$, and it follows from the tube theorem that orbits $\orb_p$ and $\orb_q$ have the same local action type if an only if the isotropy representations of $G_p$ and $G_q$ are isomorphic. Further properties of these partitions are listed below.

\begin{theorem}
    \label{thm:stratification_and_bundle}
    Given a point $p \in \am$, we denote the local action type of $\orb_p$ by $\am_p^\approx \sub \am$ and the orbit type of $\orb_p$ by $\am_p^\sim$. Moreover, we index the partition of $\am$ into distinct orbit types by a set $J$, i.e., $\am = \bigsqcup_{j \in J}\set{\am_j^\sim}$.
   \begin{enumerate}
       \item For each $p \in \am$, the subset $\am_{p}^{\approx} \sub \am$ is a locally closed $\ag$-invariant smooth submanifold of $\am$, the quotient space $\am_p^\approx/\ag \sub \ospace$ is a smooth manifold, and the projection $\am_p^\approx \to \am_p^\approx/\ag \sub \ospace$ induces a smooth fiber bundle $\orb_p \hookrightarrow \am_p^\approx \to \am_p^\approx/\ag$ with fiber $\orb_p \approx \ag/\ag_p$.
       \item The partition $\am = \bigsqcup_{j \in J} \set{\am_j^\sim}$ is a stratification, i.e., each $\am_j^\sim$ is a locally closed submanifold of $\am$ with the property that $\cl(\am_j^\sim) \setminus \am_j^\sim  \sub \am$ is a union of submanifolds $\am_k^\sim$ with $\dim(\am_k^\sim) < \dim(\am_j^\sim)$.
   \end{enumerate}
\end{theorem}
\begin{proof}
    See \cite[Theorem 2.6.7 and Section 2.7]{Duistermaat_Lie_1999}
\end{proof}

Finally, we say that a local action type $\am_p^\approx$ is \textit{principal} if it is maximal in the sense that $\dim(\am_p^\approx) = \dim(\am)$, and we denote the union of principal local action types by $\amprinc$. Moreover, we say that an infinitesimal type is maximal if all the orbits of its boundary points have a lower dimension than those of its interior points. An orbit of maximal infinitesimal type is called \textit{regular}, and we denote the union of regular orbits by $\am^\text{reg}$. Orbits that are not regular are called \textit{singular}, and non-principal regular orbits are called \textit{exceptional}. The statement that \enquote{most} orbits must be of the same diffeomorphism class can now be formulated as follows.
\begin{theorem}[principal orbit theorem]
    \label{thm:Principal_Orbit_Theorem}
    The submanifold $\amprinc$ is non-empty, connected, and consists of precisely one local action type. Moreover, the stratification of $\am \setminus \am^\text{reg}$ in \Cref{thm:stratification_and_bundle} only involves orbit types $\am_j^\sim$ with $\codim(\am_j^\sim) \geq 2$.
\end{theorem}
\begin{proof}
    See \cite[Theorem 2.8.5]{Duistermaat_Lie_1999}
\end{proof}
In other words, \Cref{thm:Principal_Orbit_Theorem} says that once the principal orbit type is determined, the exceptional and singular orbits can only appear in submanifolds of codimension of at least 1 and 2, respectively.

\subsection{Local classification of $\so(3)$-actions}
\label{ssec:Local_classification_of_SO(3)-actions}

It follows from \Cref{thm:Bochner_Linearization} and \Cref{thm:Tube_Theorem} that the possible local orbit structures of an action $\so(3) \acts \am$ are classified by the closed Lie subgroups $\asg \leq \so(3)$ and their representations of dimension $\dim(\am)-\dim(\so(3))+\dim(\asg)$. We now proceed to listing all such subgroups and representations along with the associated orbit types and local orbit structures. Our presentation in this section is heavily influenced by \cite{Melvin_4-Manifolds_1986}.

Up to conjugacy, the positive-dimensional proper subgroups are $\so(2)$ and $\oo(2)$, and the nontrivial discrete subgroups are the cyclic groups $C_n$, the dihedral groups $D_n$ and the symmetry groups of the Platonic solids, i.e., the tetrahedral group $A_4$, the octahedral group $S_4$ and the icosahedral group $A_5$, see e.g. \cite{Oliver_Weight_1979}. Since we are interested in 4-manifolds, it suffices to consider the representations $\rho$ with $\dim(\rho) = 1$ for the discrete subgroups, $\dim(\rho) = 2$ for $\so(2)$ and $\oo(2)$, and $\dim(\rho) = 4$ for $\so(3)$. Whenever we refer to the complete set of representations of these subgroups in the remainder of this section, it is understood that we only consider the representations of the relevant dimension.

Let us denote the trivial representation of any group in any dimension by $\trivrep$. We start by reviewing the nontrivial 1-dimensional real representations of the discrete subgroups. In terms of the usual presentations
\begin{align*}
    C_n = \la r \mid r^n=\id  \ra, \quad D_n = \la r,s \mid r^n=s^2=(sr)^2=\id \ra,
\end{align*}
of the cyclic and dihedral groups, the only nontrivial representation $\rho_r$ of $C_n$, defined by $\rho_r(r)=-\identity_{\R}$, occurs when $n$ is even. For an odd $n$, the group $D_n$ has only one nontrivial representation $\rho_s$, defined by
\begin{align}
    \rho_s(r) = \identity_{\R}, \quad \rho_s(s) = -\identity_{\R},
\end{align}
and for even $n$ it has two more representations $\rho_r$ and $\rho_{rs}$, defined by
\begin{alignat*}{2}
    \rho_r(r) &= - \identity_{\R}, \quad & \rho_r(s) &= \identity_\R \\
    \rho_{rs}(r) &= -\identity_{\R}, \quad & \rho_{rs}(s) &= -\identity_\R.
\end{alignat*}
The alternating groups $A_4$ and $A_5$ have no nontrivial representations, and the only nontrivial representation of $S_4$ is the sign representation $\sgnrep$.

As for the nontrivial 2-dimensional representations of the positive-dimensional subgroups, the representations of $\so(2)$ form an infinite family $\rho_n, n \geq 1$ defined by $\rho_n (\theta) = R_{n\theta}$, where we have labeled the elements of $\so(2) \approx \sph^1 \sub \R^2$ by $\theta$, and $R_\theta$ is the rotation by the angle $\theta$ in $\R^2$. Writing $\oo(2) =\so(2) \rtimes \Z_2$ and denoting the generator of $\Z_2$ by $S$, the representations of $\oo(2)$ are $\rho_R, \rho_-$ and $\rho_n, n \geq 1$, which are defined as
\begin{alignat*}{2}
        \rho_R(\theta) &= \identity_{\R^2}, \quad &\rho_R(S) &= (x,y) \mapsto (x,-y) \\
        \rho_-(\theta) &= \identity_{\R^2}, &\rho_-(S) &= -\identity_{\R^2} \\
        \rho_n(\theta) &= R_{n \theta},     &\rho_n(S) &= (x,y) \mapsto (x,-y).
\end{alignat*}
Finally, the irreducible representations $\rho_\ell$ of $\so(3)$ have dimension $2\ell + 1$, so the only nontrivial 4-dimensional representation is $\rho_0 \oplus \rho_1$, where $\rho_0$ is the trivial 1-dimensional representation and $\rho_1$ is the standard representation on $\R^3$ by rotations.

To topologically classify the orbits $\orb_p \approx \so(3)/\so(3)_p$ of $\so(3) \acts \am$ corresponding to each possible isotropy group $\so(3)_p$, we start by noting that $\so(3)/\so(2) \approx \sph^2$. The factor $\Z_2$ in $\oo(2) = \so(2) \rtimes \Z_2$ acts by the antipodal map on $\so(3)/\so(2) \approx \sph^2$, which gives $\so(3)/\oo(2) \approx \R\pp^2$. The quotients $\so(3)/\adsg$ for a discrete subgroup $\adsg \leq \so(3)$ have been studied thoroughly, see e.g. \cite[Section 6.2]{Orlik_Seifert_1972} or \cite[Part III]{Wolf_Spaces_2011}, and for the subgroups $C_n$ and $D_n$ they are called lens spaces $L(2n,1)$ and prism manifolds $P(n,1)$, respectively. We remark that $L(4,1)$ and $P(1,1)$ are diffeomorphic to each other since they are both quotients of $\so(3)$ by $\Z_2$, but for higher $n$ the lens paces and prism manifolds are distinct. The quotients by $A_4$, $S_4$ and $A_5$ are called the tetrahedral manifold $\tetramanifold$, the octahedral manifold $\octamanifold$ and icosahedral manifold $\icomanifold$, respectively.

The only further property of these quotients by discrete subgroups that we will need is the following relation between their fundamental groups. If $\Gamma \leq \so(3)$ is a discrete subgroup, its lift in the double covering $\mathrm{U}(2) \to \so(3)$ is a discrete subgroup $\widetilde{\Gamma} \leq \mathrm{U}(2)$, and since $\mathrm{U}(2) \approx \sph^3$, we have $\pi_1(\so(3)/\Gamma) = \widetilde{\Gamma}$. Moreover, if $\Gamma_1 \triangleleft \Gamma_2$ is a normal subgroup, then $\widetilde{\Gamma}_1 \triangleleft \widetilde{\Gamma}_2$. The preceding discussion is summarized in the table below.

\begin{center}
    \begin{tabular}{lllll}
        \toprule
        $\asg$ & $\dim(\asg)$ & $\so(3)/\asg$ &  $\dim(\rho) = 1 + \dim(\asg)$ & Comment \\
        \midrule
        $\set{\id}$  & 0 & $\R \pp^3$ & $\trivrep$ & \\
        $C_n$ & 0 & $L(2n,1)$ & $\left\{
                                \begin{array}{ll}
                                \trivrep         & \qquad \quad \, n \text{ even},\\
                                \trivrep, \rho_r & \qquad \quad \, n \text{ odd}.
                                \end{array}
        \right.$  & $\pi_1(\so(3)/C_n) \triangleleft \pi_1(\so(3)/C_{2n})$  \\
        $D_n$ & 0 & $P(n,1)$ & $\left\{
                                \begin{array}{ll}
                                \trivrep, \rho_s & n \text{ even},\\
                                \trivrep, \rho_r, \rho_s, \rho_{rs} & n \text{ odd}.
                                \end{array}
                                \right.$ & $\pi_1(\so(3)/C_n) \triangleleft \pi_1(\so(3)/D_n)$ \\
        $A_4$ & 0 & $\tetramanifold$ & $\trivrep$ &  \\
        $S_4$ & 0 & $\octamanifold$ & $\trivrep, \sgnrep$ & $\pi_1(\so(3)/A_4) \triangleleft \pi_1(\so(3)/S_4)$  \\
        $A_5$ & 0 & $\icomanifold$ & $\trivrep$ &  \\
        $\so(2)$ & 1 & $\sph^2$ & $\trivrep, \rho_n$ & \\
        $\oo(2)$ & 1 & $\R \pp^2$ & $\trivrep, \rho_n, \rho_R, \rho_-$ & \\
        $\so(3)$ & 3 & $\set{p}$ & $\trivrep, \rho_0 \oplus \rho_1$ & \\
        \bottomrule
    \end{tabular}
\end{center}

Given the subgroups of $\so(3)$ and the relevant representations thereof, we can use \Cref{thm:Bochner_Linearization} and \Cref{thm:Tube_Theorem} to list all the possible local orbit structures $\so(3) \times_{\asg} \ball^{1+\dim(\asg)}$ for an action $\so(3) \acts \am^4$. We start with the discrete subgroups, where the orbits are 3-dimensional, and the orbit space is a 1-dimensional manifold by \Cref{thm:stratification_and_bundle}, possibly with a boundary. By \Cref{thm:Tube_Theorem}, trivial representations give open submanifolds of $\am$ belonging to a single local action type, and the corresponding points in the orbit space $\ospace$ thus belong to the interior of $\ospace$. Hence, it suffices to consider the nontrivial representations. 

Let us first consider the case of $C_{2m}$ for an odd $m$ acting on $\ball^1$ by the representation $\rho_r$ and denote the projection to the associated bundle by $\pi \colon \so(3) \times \ball^1 \to \so(3) \times_{C_{2m}} \ball^1$. It is clear that
\begin{align*}
    \pi(\so(3)\times \set{0}) \approx \so(3)/C_{2m} \approx L(4m,1),
\end{align*}
but for $x \neq 0$, we have $\pi(\ael ,x) = \pi(\ael \cdot r,-x)$ for every $\ael \in \so(3)$, where $\ael \cdot r$ denotes the right action of $r \in C_{2m}$ on $\ael \in \so(3)$. Hence,
\begin{align*}
    \pi(\so(3) \times \set{x}) \approx \so(3)/C_m \approx L(2m,1),
\end{align*}
and it follows that locally, the orbit space is a half-closed interval with lens spaces $L(2m,1)$ corresponding to the interior points and the lens space $L(4m,1)$ corresponding to the boundary point. The rest of the cases are similar, and the results are listed in the table below. In particular, for each discrete subgroup $\adsg \leq \so(3)$ with nontrivial 1-dimensional representations, any exceptional orbit $\so(3)/\adsg$ has a neighborhood that is a line bundle over $\so(3)/\adsg$.

\begin{center}
    \begin{tabular}{lll}
        \toprule
        $C_{2m}$ & $D_{2m}$ & $S_4$ \\
        \midrule
        $\begin{array}{ll}
            \rho_r & \begin{tikzpicture}[baseline=(current bounding box.center)]
                        \draw (0,0) -- node[above] {$L(2m,1)$} (1.5,0);
                        \fill (1.5,0) circle (2pt);
    \node at (2.3,0) {$L(4m,1)$};
                     \end{tikzpicture}
         \end{array}$ &
         $\begin{array}{ll}
            \rho_r & \;\, \begin{tikzpicture}[baseline=(current bounding box.center)]
                        \draw (0,0) -- node[above] {$P(m,1)$} (1.5,0);
                        \fill (1.5,0) circle (2pt);
                        \node at (2.3,0) {$P(2m,1)$};
                     \end{tikzpicture}
         \end{array}$ &
         $\begin{array}{ll}
            \sgnrep & \begin{tikzpicture}[baseline=(current bounding box.center)]
                         \draw (0,0) -- node[above] {$\tetramanifold$} (1.5,0);
                         \fill (1.5,0) circle (2pt);
                         \node at (1.8,0) {$\octamanifold$};
                      \end{tikzpicture}
         \end{array}$ \\
         &
         $\begin{array}{ll}
            \rho_s \;\, & \begin{tikzpicture}[baseline=(current bounding box.center)]
                        \draw (0,0) -- node[above] {$L(4m,1)$} (1.5,0);
                        \fill (1.5,0) circle (2pt);
                        \node at (2.3,0) {$P(2m,1)$};
                     \end{tikzpicture}
          \end{array}$ & \\
         &
         $\begin{array}{ll}
            \rho_{rs} \mkern1mu & \begin{tikzpicture}[baseline=(current bounding box.center)]
                            \draw (0,0) -- node[above] {$P(m,1)$} (1.5,0);
                            \fill (1.5,0) circle (2pt);
                            \node at (2.3,0) {$P(2m,1)$};
                        \end{tikzpicture}
          \end{array}$ & \\
          \bottomrule
    \end{tabular}
\end{center}

We proceed to classify the orbit structures when $\asg \leq \so(3)$ is one of the positive-dimensional subgroups. Unlike in the case of discrete subgroups, the quotient space can be 2-dimensional and there can be singular orbits which appear at the boundary of the orbit space.

Let us consider the group $\so(2)$ acting on $\ball^2$ by one of the representations $\rho_n$. We have that
\begin{align*}
    \pi(\so(3) \times \set{(0,0)}) = \so(3)/\so(2) \approx \sph^2,
\end{align*}
but $\pi(\ael, \mathbf{x}) = \pi(\ael \cdot 2\pi/n, R_{2\pi/n} \mathbf{x})$ for every $\ball^2 \ni \mathbf{x} \neq 0$, so
\begin{align*}
    \pi(\so(3) \times \set{\mathbf{x}}) \approx \so(3)/C_n \approx L(2n,1).
\end{align*}
It thus follows that the orbit space is a half-open interval where each interior point corresponds to an $L(2n,1)$-orbit and the singular orbit corresponding to the boundary is $\sph^2$.

The same story can be repeated almost word for word for the representation $\rho_n$ of $\oo(2)$, but this time the antipodal action by $S \in \Z_2 < \oo(2)$ yields prism manifolds $P(n,1)$ at the interior points and a projective plane $\R\pp^2$ at the boundary. The remaining representations $\rho_R$ and $\rho_-$ of $\oo(2)$ can be treated similarly, and the result is a 2-dimensional orbit space with $\sph^2$ as the principal orbit type and $\R \pp^2 $ as exceptional orbits.

Finally, the representation $\rho_0 \oplus \rho_1$ of $\so(3)$ yields the familiar 2-dimensional orbit space with fixed points at the boundary and $\sph^2$-orbits at interior points. These results are summarized in the table below.

\begin{center}
    \begin{tabular}{lll}
        \toprule
        $\so(2)$ & $\oo(2)$ & $\so(3)$ \\
        \midrule
        $\begin{array}{ll}
            \rho_n & \begin{tikzpicture}[baseline=(current bounding box.center)]
                        \draw (0,0) -- node[above] {$L(2n,1)$} (1.5,0);
                        \fill (1.5,0) circle (2pt);
                        \node at (1.9,0) {$\sph^2$};
                     \end{tikzpicture}
        \end{array}$ &
        $\begin{array}{ll}
            \rho_n & \begin{tikzpicture}[baseline=(current bounding box.center)]
                        \draw (0,0) -- node[above] {$P(n,1)$} (1.5,0);
                        \fill (1.5,0) circle (2pt);
                        \node at (2.0,0) {$\R \pp^2$};
                     \end{tikzpicture}
            \end{array}$ &
            $\begin{array}{ll}
            \rho_0 \oplus \rho_1 & \begin{tikzpicture}[baseline=(current bounding box.center)]
                        \coordinate (A) at (0,0);
                        \coordinate (B) at (2,0);
                        \draw (A) -- node[below] {$\set{p}$} (B);
                        \draw[dashed] (A)  arc[start angle=180,end angle=0,radius=1] node[above, midway] {$\sph^2$};
                     \end{tikzpicture}
        \end{array}$ \\
        &
        $\begin{array}{ll}
             \rho_R & \begin{tikzpicture}[baseline=(current bounding box.center)]
                        \coordinate (A) at (0,0);
                        \coordinate (B) at (2,0);
                        \draw (A) -- node[below] {$\R \pp^2$} (B);
                        \draw[dashed] (A)  arc[start angle=180,end angle=0,radius=1] node[above, midway] {$\sph^2$};
                    \end{tikzpicture} \\
         \end{array}$  \\
         &
         $\begin{array}{ll}
             \rho_- & \begin{tikzpicture}[baseline=(current bounding box.center)]
                        \coordinate (A) at (0,0);
                        \coordinate (B) at (2,0);
                        \draw[dashed] (A)  arc[start angle=180,end angle=0,radius=1] node[above, midway] {$\sph^2$};
                        \draw[dashed] (B)  arc[start angle=0,end angle=-180,radius=1];
                        \fill (1,0) circle (2pt);
                        \node at (1,0.4) {$\R \pp^2$};
                    \end{tikzpicture}  \\
             \end{array}$ & \\
          \bottomrule
    \end{tabular}
\end{center}

\section{Classification of simply connected 4-manifolds with an $\so(3)$-action}
\label{sec:Classification_of_simply_connected_4-manifolds}
In this section we prove the results summarized in \Cref{thm:B,thm:C} in the Introduction. \Cref{thm:C} is proven in \Cref{ssec:Diffeomorphism_classification} by determining which of the local orbit structures in \Cref{ssec:Local_classification_of_SO(3)-actions} can be pasted together to form a simply connected manifold. \Cref{thm:B} is obtained in \Cref{ssec:Spherically_symmetric_Lorentzian_4-manifolds} as a consequence of \Cref{thm:C}. For the remainder of the paper, we denote the homotopy groups of a topological space $X$ by $\pi_i(X)$. In particular, $\pi_0(X)$ is the set of connected components of $X$.

\subsection{Diffeomorphism classification}
\label{ssec:Diffeomorphism_classification}
The main tool in determining which of the local orbit structures can be pasted together is the principal orbit theorem (\Cref{thm:Principal_Orbit_Theorem}), which implies that there exists a unique principal orbit type, and that the exceptional and singular orbits must occupy submanifolds of positive codimension. \Cref{thm:stratification_and_bundle} implies in particular that the open submanifold $\amprinc$ is a fiber bundle, which is the main topological input that we use to determine the global diffeomorphism type of $\am$. We start with the following simple observation that we will use repeatedly.
\begin{lemma}
    \label{lem:simple_connectedness_of_base}
    Suppose that $\orb \hookrightarrow \am \to \basem$ is a fiber bundle with a simply connected total space $\am$ and a connected fiber $\orb$. Then the base $\basem$ is also simply connected. 
\end{lemma}
\begin{proof}
   The long exact sequence
    \begin{align*}
        \ldots \to \pi_i(\mathcal{O}) \to \pi_i(\am) \to \pi_i(\mathcal{B}) \to \pi_{i-1}(\mathcal{O}) \to \ldots
    \end{align*}
   of homotopy groups of the bundle contains the short exact sequence
   \begin{align*}
    0 \cong \pi_1(\am) \to \pi_1(\basem) \to \pi_0(\orb) \cong 0,
   \end{align*}
   from which it follows that $\pi_1(\basem) = 0$.
\end{proof}

We start the diffeomorphism classification with the simplest case of 3-dimensional principal orbits, where the orbit space is 1-dimensional and there can be at most two boundary components. For each $n \geq 1$, we define
\begin{align*}
    \lbundle_n \coloneqq \so(3) \times_{\so(2)} \ball^2 \qquad \text{and} \qquad \pbundle_n \coloneqq \so(3) \times_{\oo(2)} \ball^2,
\end{align*}
where $\so(2)$ and $\oo(2)$ act on $\ball^2$ by the representations $\rho_n$. Moreover, for any $\so(3)$-equivariant diffeomorphism $\psi$ of $L(2n,1)$ or $P(n,1)$ we define the closed manifolds
\begin{align*}
    \lbundle_n \cup_\psi \lbundle_n, \qquad \pbundle_n \cup_\psi \pbundle_n \qquad \text{and} \qquad \lbundle_2 \cup_\psi \pbundle_1,
\end{align*}
that are obtained by gluing the bundles along the common $L(2n,1)$- or $P(n,1)$ orbits by $\psi$.
\begin{theorem}
    \label{thm:smooth_cohomogeneity-1_classification}
    Let $\am$ be a smooth simply connected 4-manifold such that there exists a smooth effective action $\so(3) \acts \am$. If the dimension of principal orbits is 3, then $\am$ is equivariantly diffeomorphic to one of the local orbit structures $\lbundle_n$, or to one of the manifolds $\lbundle_n \cup_\psi \lbundle_n$, $\lbundle_2 \cup_\psi \pbundle_1$ and $\pbundle_2 \cup_\psi \pbundle_2$.
\end{theorem}
\begin{proof}
    \emph{There must be non-principal orbits:}
    Towards a contradiction, assume that all orbits are principal. The classification of the local orbit structures in \Cref{ssec:Local_classification_of_SO(3)-actions} implies that $\am$ is an $\orb$-bundle over a 1-dimensional base $\basem$, where $\orb$ is one of the 3-dimensional orbits $\tetramanifold, \octamanifold, \icomanifold, L(2n,1), P(n,1)$ and $\R\pp^3$, all of which are non-simply connected.

    The bundle $\mathcal{O} \hookrightarrow \am \to \mathcal{B}$ gives rise to a long exact sequence of homotopy groups containing the short exact sequence
    \begin{align*}
        0 \cong  \pi_2(\mathcal{B}) \to \pi_1(\mathcal{O}) \to \pi_1(\am) \cong 0,
    \end{align*}
    which implies $\pi_1(\mathcal{O}) = 0$, a contradiction.

    \smallskip \noindent
    \emph{There must be singular orbits:}
    Suppose that there are no singular orbits. Since the orbits are 3-dimensional, the orbit space is a 1-dimensional manifold with boundary by \Cref{thm:stratification_and_bundle}, with the boundary points corresponding to exceptional orbits. If there is only one such orbit, $\am$ is diffeomorphic to one of the local orbit structures with exceptional orbits in the second table in \Cref{ssec:Local_classification_of_SO(3)-actions}. But all those spaces are line bundles over non-simply connected spaces, thus non-simply connected.

    If there are two exceptional orbits, the orbit space is a closed interval with principal orbits $\orb_P$ corresponding to the interior points and exceptional orbits $\orb_1$ and $\orb_2$ corresponding to the boundary points, where the possible combinations of $\orb_P$, $\orb_1$ and $\orb_2$ are
    \begin{center}
    \begin{tabular}{ll}
        \toprule
        $\orb_P$ & $\orb_1$ and $\orb_2$ \\
        \midrule
        $L(2m,1)$ & $L(4m,1)$ or $P(m,1)$ \\
        $P(m,1)$ & $P(2m,1)$ \\
        $\tetramanifold$ & $\octamanifold$. \\
        \bottomrule
    \end{tabular}
    \end{center}
    Let $U_1 = \am \setminus \orb_2$ and $U_2 = \am \setminus \orb_1$ so that $U_1 \cap U_2$ is homotopy equivalent to the connected space $\orb_P$ and the sphere bundle $S(U_i)$ of the line bundle $U_i$ is a double cover. Since the sphere bundle $S(U_i)$ is homotopy equivalent to $U_1 \cap U_2$, it follows that the inclusions $U_1 \cap U_2 \hookrightarrow U_i$ induce non-surjective maps of the fundamental groups. Hence, it follows from the Seifert-Van Kampen theorem that $\pi_1(\am) \neq 0$.

    \smallskip \noindent
    \emph{Classification of the simply connected manifolds:}
    It remains to consider the manifolds $\lbundle_n \cup_\psi \lbundle_n$, $\lbundle_2 \cup_\psi \pbundle_1$ and $\pbundle_n \cup_\psi \pbundle_n$. We first note that the manifold $\lbundle_n \cup_\psi \lbundle_n$ is a union of two copies of the simply connected bundle $\lbundle_n$ with intersection homotopy equivalent to the connected orbit $L(2n,1)$. Hence, it follows from the Seifert-Van Kampen theorem that $\pi_1(\lbundle_n \cup_\psi \lbundle_n)=0$ for any $\psi$.

    Let us then consider the manifolds $\am = \lbundle_2 \cup_\psi \pbundle_1$. Let $U_1 = \am \setminus \R\pp^2$ and $U_2 = \am \setminus \sph^2$ as above so that the sphere bundle $\sph^1 \hookrightarrow S(\pbundle_1) \to \R\pp^2$ of the disk bundle $\pbundle_1$ gives rise to the exact sequence
    \begin{align*}
        \ldots \to \pi_1(\sph^1) \to \pi_1(U_1 \cap U_2) \to \pi_1(\R\pp^2) \to \pi_0(\sph^1) \cong 0.
    \end{align*}
    It follows that the inclusion $U_1 \cap U_2 \hookrightarrow \pbundle_1$ induces a surjective map of fundamental groups, so we get $\pi_1(\lbundle_2 \cup_\psi \pbundle_1)=0$ for all $\psi$.

    Finally, let us consider the manifolds $\am = \pbundle_n \cap \pbundle_n$. Let $U_1 = \am \setminus \R\pp^2$ and $U_2 = \am \setminus \R\pp^2$ be as above so that $U_1 \cup U_2 = \am$ and $U_1 \cap U_2$ is homotopy equivalent to $P(n,1)$. Again, it follows from the exact sequence
    \begin{align*}
        \ldots \to \pi_1(\sph^1) \to S(U_1 \cap U_2) \to \pi_1(\R\pp^2) \to \pi_0(\sph^1) \cong 0
    \end{align*}
    of homotopy groups of the sphere bundles $\sph^1 \hookrightarrow S(\pbundle_n) \to \R\pp^2$ that the inclusions $\iota_i \colon U_1 \cap U_2 \hookrightarrow U_i$ induce surjective maps $\iota_i^*$ of the fundamental groups and $\ker(\iota_i^*)$ is a normal subgroup of index $2$. It thus follows from the Seifert-Van Kampen theorem that
    \begin{align*}
        \pi_1(\pbundle_n \cup_\psi \pbundle_n) = \frac{\pi_1(U_1 \cap U_2)}{\ker(\iota_1^*) \ker(\iota_2^*)} = \frac{\pi_1(P(n,1))}{N \psi^*N},
    \end{align*}
    where $N = \ker(\iota_1^*)$. For any $n \geq 3$, a subgroup $N$ of index 2 in $\pi(P(n,1))$ contains the cyclic group $C_{2n}$, and it follows that $\psi^*N = N$. Hence, $\pi_1(\pbundle_n \cup_\psi \pbundle_n) = \Z_2 \neq 0$ for $n \geq 3$. Finally, we recall that $P(1,1) = L(2,1)$.
\end{proof}

When the principal orbits are 2-dimensional, the interior of the orbit space $\ospace$ is a 2-dimensional manifold, and there are more ways to glue together the local orbit structures from \Cref{ssec:Local_classification_of_SO(3)-actions} than in the case of a 1-dimensional orbit space. Consequently, an argument using simple connectedness of $\am$ directly becomes more difficult. Fortunately, all simply connected manifolds are orientable, but the local orbit structure of $\so(3) \acts \am$ with the isolated exceptional $\R \pp^2$-orbit turns out to be non-orientable. For future reference, we also note that the local orbit structure with non-orientable $\R\pp^2$-orbits occupying a 3-dimensional submanifold is in fact orientable.
\begin{lemma}
    \label{lem:non-orientability_of_twisted_models}
    If $\oo(2)$ acts on $\ball^2$ by the representation $\rho_-$, the resulting associated bundle $\so(3) \times_{\oo(2)} \ball^2$ is non-orientable. If $\oo(2)$ acts on $\ball^2$ by the representation $\rho_R$, the corresponding bundle is orientable.
\end{lemma}
\begin{proof}
    Let us denote by $\mathcal{F}_-$ and $\mathcal{F}_R$ the associated bundles $\so(3) \times_{\oo(2)} \ball^2$ where $\oo(2)$ acts on $\ball^2$ by the representations $\rho_-$ and $\rho_R$, respectively. We start by considering the associated bundle $L = \so(3) \times_{\oo(2)} \ball^1$ where $\oo(2)$ acts on $\ball^1$ by the nontrivial representation $\rho_S$ defined by $\rho_S(\theta) = \identity_\R$ and $\rho_S(S) = -\identity_\R$. This is the tautological line bundle over $\R\pp^2$ with the nontrivial first Stiefel-Whitney class $w_1(L) \in H^2(\R\pp^2, \Z_2) = \Z_2$, and we write $a = w_1(L)$ for the generator of $\Z_2$. Since $\rho_- = \rho_S \oplus \rho_S$ and $\rho_R = \rho_S \oplus \identity_\R$, we have $\mathcal{F}_- = L \oplus L$ and $\mathcal{F}_R = L \times \R$. It follows immediately that $\mathcal{F}_R$ is orientable since the total space of $L$ is orientable.

    Let us recount the standard method for computing $w_1(T\mathcal{F}_-)$, denoting by $\pi \colon \mathcal{F}_- \to \R\pp^2$ the projection. We start with the short exact sequence
    \begin{align*}
        0 \to \pi^*(\mathcal{F}_-) \to T\mathcal{F}_- \to \pi^*(T\R\pp^2) \to 0
    \end{align*}
    of vector bundles over the space $\mathcal{F}_-$, where the first map is the inclusion of the vertical tangent space $\pi^*(\mathcal{F}_-) \sub T\mathcal{F}_-$ and the second map is $d\pi$. The Whitney product formula and the naturality of the Stiefel-Whitney classes, respectively, give
    \begin{align*}
        w_1(T\mathcal{F}_-) =  w_1(\pi^*(\mathcal{F}_-)) + w_1(\pi^*(T\R\pp^2)) = \pi^*(w_1(\mathcal{F}_-)) + \pi^*(w_1(T\R\pp^2)).
    \end{align*}
    Since the projection $\pi$ is a homotopy equivalence, we have $w_1(T\mathcal{F}_-) = 0$ if and only if $w_1(\mathcal{F}_-)+w_1(T\R\pp^2) = 0$.
    
    However, given that $\mathcal{F}_- = L \oplus L$ and $w_1(T\R\pp^2) = a$, the Whitney product formula gives
    \begin{align*}
        w_1(\mathcal{F}_-)+w_1(T\R\pp^2) = a + a + a = a \neq 0, 
    \end{align*}
    so the manifold $\mathcal{F}_-$ is not orientable.
\end{proof}

Having ruled out the isolated exceptional orbits, the remaining non-principal orbits must be singular fixed points or exceptional $\R \pp^2$-orbits corresponding to the boundary of the orbit space. We start with the simpler case where the fixed points are absent.

\begin{theorem}
    \label{thm:smooth_cohomogeneity-2_classification_no_fixed_points}
    Let $\am$ be a smooth simply connected 4-manifold such that there exists a smooth effective action $\so(3) \acts \am$ with principal orbits of dimension 2. If the set $\Gamma \sub \am$ of fixed points is empty, then $\am$ is diffeomorphic to one of the $\sph^2$-bundles $\R^2 \times \sph^2$, $\sph^2 \times \sph^2$ and $\sph^3 \times_{\sph^1} \sph^2$, where $\sph^3 \times_{\sph^1} \sph^2$ is the associated fiber bundle obtained by letting $\sph^1$ act on $\sph^2$ by rotations and on $\sph^3$ by the Hopf fibration. Moreover, the action $\so(3) \acts \am$ on the trivial bundles is equivalent to the action of $\so(3)$ on the $\sph^2$-fibers by standard action $\so(3) \acts \sph^2 \sub \R^3$.
\end{theorem}
\begin{proof} 
    \emph{The principal orbit type is $\sph^2$:}
    Towards a contradiction, suppose that the principal orbit type is $\R \pp^2$. It follows from the classification of the local orbit structures in \Cref{ssec:Local_classification_of_SO(3)-actions} that every orbit is $\R\pp^2$, and we thus conclude by \Cref{thm:stratification_and_bundle} that $\am$ is an $\R \pp^2$-bundle over a 2-dimensional base manifold $\basem$. The total space $\am$ is simply connected and the fiber $\R\pp^2$ is connected, so it follows from \Cref{lem:simple_connectedness_of_base} that $\pi_1(\basem) = 0$, and consequently $\basem \approx \R^2$ or $\basem \approx \sph^2$.
    
    The only $\R \pp^2$-bundle over the contractible base $\R^2$ is the non-orientable trivial bundle $\R^2 \times \R \pp^2$, and the only $\R \pp^2$-bundles over $\sph^2$ are the trivial bundle $\sph^2 \times \R \pp^2 $ and the twisted bundle $(\sph^3 \times_{\sph^1} \sph^2) / A$, which is the quotient of the nontrivial sphere bundle $\sph^3 \times_{\sph^1} \sph^2$ by the antipodal map $A \colon \sph^2 \to \sph^2$. All three of these bundles are non-orientable, but as a simply connected manifold, $\am$ is orientable, a contradiction.

    \smallskip \noindent
    \emph{There are no $\R\pp^2$-orbits:}
    It follows from \Cref{lem:non-orientability_of_twisted_models} that there cannot be isolated $\R\pp^2$-orbits. Hence, the classification of the local orbit structures in \Cref{ssec:Local_classification_of_SO(3)-actions} and \Cref{thm:stratification_and_bundle} imply that $\am \setminus \amprinc$ is a union of $\R\pp^2$-bundles over a 1-dimensional base manifolds, that is, over $\R$ or $\sph^1$. Moreover, the orbit space $\ospace$ has a boundary component diffeomorphic to each base. We consider each case separately.

    If there exists a component $\mathcal{F}$ of $\am \setminus \amprinc$ with $\sph^1$ as the base, choose a neighborhood $\mathcal{G}$ of $\mathcal{F}$ by taking a union of the neighborhoods in \Cref{ssec:Local_classification_of_SO(3)-actions} and take an open submanifold $U \sub \am$ such that $U/\so(3) \cap \mathcal{G} / \so(3) \sub \interior (\ospace)$ is diffeomorphic to an annulus $\mathbb{A}$ and $U \cup \mathcal{G} = \am$. The neighborhood $\mathcal{G}$ is a line bundle over $\R\pp^2 \times \sph^1$ and the sphere bundle $S(\mathcal{G})$ is a double cover of $\R\pp^2 \times \sph^1$. Moreover, we have that $S(\mathcal{G})$ is homotopy equivalent to $\mathcal{G} \cap U$. If $\iota \colon \mathcal{G} \cap U \hookrightarrow \am$ denotes the inclusion, it thus follows that $\iota^*(\pi_1(\mathcal{G} \cap U)) \sub \pi_1(\mathcal{G})$ is a subgroup of index 2. In particular, $\iota^*$ is not surjective, so it follows from the Seifert-Van Kampen theorem that
    \begin{align*}
        \pi_1(\am) \cong \pi_1(\mathcal{G}) \ast_{\pi_1(\mathcal{G} \cap U)} \pi_1(U) \neq 0.
    \end{align*}

    Similarly, if there exists a component $\mathcal{F}$ of $\amprinc$ with $\R$ as the base, we can pick a neighborhood $\mathcal{G}$ of $\mathcal{F}$ and an open submanifold $U \sub \am$ such that $\mathcal{G}/\so(3) \cap U/\so(3) \approx \R^2$ and $U \cup \mathcal{G} = \am$. The previous argument then gives $\pi_1(\am) \neq 0$.

    \smallskip \noindent
    \emph{$\am$ is diffeomorphic to one of the models:}
    We thus conclude that $\am$ is an $\sph^2$-bundle, and since $\am$ is simply connected, it follows from \Cref{lem:simple_connectedness_of_base} that the base is diffeomorphic to either $\R^2$ or $\sph^2$. The only $\sph^2$-bundle over the contractible base $\R^2$ is $\R^2 \times \sph^2$, and the $\sph^2$-bundles over $\sph^2$ are all isomorphic to $\sph^2 \times \sph^2$ or $\sph^3 \times_{\sph^1} \sph^2$ as sphere bundles \cite{Steenrod_Classification_1944}.
\end{proof}

Finally, we consider the more complicated case where the set of fixed points is non-empty. The main difficulty compared to \Cref{thm:smooth_cohomogeneity-2_classification_no_fixed_points} is that the boundary of the orbit space is non-empty, so the whole manifold is no longer a fiber bundle. Moreover, the set $\Gamma \sub \am$ of fixed points can be more complicated than necessary in the sense that there exists a manifold $\widetilde{\am}$ and an action $\so(3) \acts \widetilde{\am}$ such that $\am$ is equivariantly embedded in $\widetilde{\am}$ and the set $\Gamma \sub \widetilde{\am}$ has fewer connected components than $\Gamma \sub \am$. We start by providing a criterion for the existence of such an embedding that also preserves the orientation of the submanifold $\Gamma$.

\begin{lemma}
    \label{lem:embedding_lemma}
    Let $\am$ be a smooth 4-manifold such that there exists a smooth effective action $\so(3) \acts \am$ and the set $\Gamma$ of fixed points has two connected components $\Gamma_1$ and $\Gamma_2$. Moreover, suppose that the orbit space $\ospace$ is a simply connected manifold with two boundary components corresponding to $\Gamma_1$ and $\Gamma_2$, and there exist points $p_1 \in \Gamma_1$ and $p_2 \in \Gamma_2$ such that their neighborhoods $U_1$ and $U_2$ provided by \Cref{thm:Bochner_Linearization} are equivariantly diffeomorphic by an orientation-preserving map. Then there exists a smooth 4-manifold $\widetilde{\am}$ with a smooth effective action $\so(3) \acts \widetilde{\am}$ such that $\Gamma \sub \widetilde{\am}$ has only one connected component, $\am$ embeds into $\widetilde{\am}$, and $\widetilde{\am} \setminus \am$ is compact, and the embedding preserves the orientation of $\Gamma$.
\end{lemma}
\begin{proof}
    The orbit space $\ospace$ is diffeomorphic to $\big( \R\times\R_{\geq 0} \big) \setminus \big( (-1,1)\times \set{0} \big)$ and $\am \setminus \Gamma$ is equivariantly diffeomorphic to $\interior(\ospace) \times \sph^2$, where $\so(3)$ acts on $\sph^2 \sub \R^3$ in the usual way. Denoting the standard coordinates on $\R \times \R_{\geq 0}$ by $(x^0,r)$ and the standard coordinates on $\sph^2$ by $(\theta,\varphi)$, define a map $F \colon \am \setminus \Gamma \to \R^4$ by $F(x^0, r, \theta, \varphi) = (x^0,r,\theta,\varphi)$, where we use the standard cylindrical coordinates on $\R^4 = \R\times\R^3$. Rewriting the coordinate expression for $F$ in terms of Cartesian coordinates in a small enough neighborhood of a point $p \in \Gamma$ shows that all the derivatives of $F$ are locally bounded, and since the submanifold $\Gamma \sub \am$ is of positive codimension, it follows that $F$ extends to a diffeomorphism from $\am$ into $\R^4 \setminus \set{x^0 \in (-1,1), (x^1)^2 + (x^2)^2 + (x^3)^2 = 0}$, where we have denoted the Cartesian coordinates of $\R^4$ by $x^i$. Finally, if $\so(3)$ acts on $\R^4$ by the representation $\rho_0 \oplus \rho_1$, the orientability condition on $U_1$ and $U_2$ implies that $F$ preserves the orientation of $\Gamma$.
\end{proof}

Having eliminated the artificial complexity in the problem, we proceed to the case where $\Gamma \sub \am$ is non-empty.

\begin{theorem}
    \label{thm:smooth_cohomogeneity-2_classification_fixed_points}
    Let $\am$ be a smooth simply connected 4-manifold such that there exists a smooth effective action $\so(3) \acts \am$. If the set $\Gamma \sub \am$ of fixed points is non-empty, then up to the embedding in \Cref{lem:embedding_lemma}, $\abs{\pi_0(\Gamma)} \leq 2$. If $\abs{\pi_0(\Gamma)} = 1$, then either $\Gamma \approx \R$ and $\am$ is equivariantly diffeomorphic to $\R^4$, where $\so(3)$ acts on $\R^4$ by the representation $\rho_0 \oplus \rho_1$, or $\Gamma \approx \sph^1$ and $\am$ is equivariantly diffeomorphic to $\sph^4$ where $\so(3)$ acts on $\sph^4 \sub \R^5$ by the representation $\rho_1 \oplus \rho_0 \oplus \rho_0$. Moreover, if $\abs{\pi_0(\Gamma)} =2$, then $\am$ is equivariantly diffeomorphic to $\R \times \sph^3$, where $\so(3)$ acts on
    \begin{align*}
        \sph^3 = \set{(x^1,x^2,x^3,x^4) \in \R^4 \mid (x^1)^2 + (x^2)^2 + (x^3)^2 + (x^4)^2 = 1 }
    \end{align*}
    by rotating the first three coordinates by the representation $\rho_1$.
    Finally, if we drop the requirement that the embedding preserves the orientation of $\Gamma$, then every non-compact $\am$ can be embedded equivariantly into $\R^4$.
\end{theorem}
\begin{proof}
    \emph{The orbit space $\ospace$ is simply connected:}
    It follows from Bochner's linearization theorem (\Cref{thm:Bochner_Linearization}) that the principal orbit type is $\sph^2$, and the principal orbit theorem (\Cref{thm:Principal_Orbit_Theorem}) together with the classification in \Cref{ssec:Local_classification_of_SO(3)-actions} implies that the remaining orbits are either singular fixed points or exceptional $\R\pp^2$-orbits. The latter can be ruled out as in the proof of \Cref{thm:smooth_cohomogeneity-2_classification_no_fixed_points}, so the orbit space is a 2-dimensional manifold with boundary components $\Gamma_i$ that are diffeomorphic to $\R$ or $\sph^1$. Since $\codim(\Gamma) \geq 3$, it follows that $\pi_1(\amprinc) = \pi_1(\am \setminus \bigsqcup \Gamma_i) = \pi_i(\am) = 0$. Hence, it follows from \Cref{lem:simple_connectedness_of_base} that the $\sph^2$-bundle $\amprinc$ must have a simply connected base, i.e., $\pi_1(\interior(\ospace)) = 0$. The only simply connected 2-manifold with a boundary component diffeomorphic to $\sph^1$ is the disk $\mathbb{D}$, so it follows that $\ospace$ is diffeomorphic to either $\mathbb{D}$ or a planar domain with boundary components that are diffeomorphic to $\R$. In the latter case, if two adjacent boundary components $\del \ospace_i$ and $\del \ospace_j$ have points $p_i$ and $p_j$ such that the neighborhoods $U_i$ and $U_j$ given by \Cref{thm:Bochner_Linearization} are related by an orientation-preserving equivariant diffeomorphism, we use \Cref{lem:embedding_lemma} to embed $\am$ into a manifold $\widetilde{\am}$ where $p_i$ and $p_j$ belong to the same connected component of $\Gamma \sub \widetilde{\am}$. Hence it suffices to consider the case where actions on adjacent boundary components have inequivalent orientations.

    \smallskip \noindent
    \emph{$\abs{\pi_0(\Gamma)} \leq 2$ implies that $\am$ is diffeomorphic to $\R^4$, $\sph^4$ or $\R \times \sph^3$:}
    Suppose first that $\abs{\pi_0(\Gamma)} = 1$ and $\Gamma \approx \R$. It follows that $\ospace$ is diffeomorphic to $\R \times \R_{\geq 0}$ and $\am \setminus \Gamma$ is the trivial $\sph^2$-bundle $\R\times \R_{>0} \times \sph^2$ over the simply connected base $\R \times \R_{>0}$. Denote the standard coordinates on $\R$ and $\R_{>0}$ in $\R \times \R_{>0}$ by $x^0$ and $r$, respectively. In terms of these coordinates, the standard spherical coordinates $(\theta,\varphi)$ on $\sph^2$ in $\am\setminus \Gamma \approx \R \times \R_{>0} \times \sph^2$ and the cylindrical coordinates on $\R^4$, define a map $F \colon \am \setminus \Gamma \to \R^4$ by $F(x^0, r, \theta, \varphi) = (x^0,r,\theta,\phi)$. In terms of the corresponding Cartesian coordinates, $F$ is a smooth function with bounded derivatives in $\am \setminus \Gamma$ and the submanifold $\Gamma$ has a positive codimension, so $F$ extends uniquely to a smooth function $F \colon \am \to \R^4$, and it is easy to see that this extension is an equivariant diffeomorphism.

    Moreover, if $\abs{\pi_0(\Gamma)} = 2$, the orbit space is diffeomorphic to the strip $[0,\pi]\times \R$ and $\am \setminus \Gamma$ is the trivial sphere bundle $(0,\pi) \times \R \times \sph^2$. Denoting the North and South poles of $\sph^3$ by $N$ and $S$, respectively, and writing $\sph^3 \setminus \set{N,S} \approx (0,\pi) \times \sph^2$, one can repeat the previous argument to show that $\am$ is equivariantly diffeomorphic to $\R \times \sph^3$.

    Finally, if $\abs{\pi_0(\Gamma)} = 1$ and $\Gamma \approx \sph^1$, the orbit space $\ospace$ is the disk $\mathbb{D}$. If $p \in \am$ is a fixed point corresponding to a boundary point $x \in \mathbb{D}$, the manifold $\am \setminus \set{p}$ has the orbit space $\mathbb{D} \setminus \set{x} \approx \R \times \R_{\geq 0}$, and it follows from the previous discussion that $\am \setminus \set{p} \approx \R^4$. The one point compactification of $\R^4$ is $\sph^4$, so $\am$ is homeomorphic to $\sph^4$. Moreover, repeating the same argument for a different point in $\Gamma$ shows that $\am$ is diffeomorphic to $\sph^4$.

    \smallskip \noindent
    \emph{We have $0<\abs{\pi_0(\Gamma)} \leq 2$:}
    We show that no orientable 4-manifold admits an action of $\so(3)$ with $\abs{\pi_0(\Gamma)} \geq 3$. It suffices to consider the case where $\abs{\pi_0(\Gamma)} = 3$ because we can always find an open submanifold of the simply connected orbit space $\ospace \sub \R^2$ with three boundary components and three ends diffeomorphic to $[0,\pi] \times \R$.

    Denote the connected components of $\Gamma$ by $\Gamma_i$ for $1 \leq i \leq 3$ and denote the corresponding boundary components of $\ospace$ by $\del \ospace_i$. Choose a point $p_i$ on each $\del \ospace_i$ and for each pair $\set{p_i,p_j}$ with $i \neq j$, choose an open submanifold $\mathcal{S}_{i,j} \sub \ospace$ diffeomorphic to the strip $[0,\pi] \times \R$ such that $\mathcal{S}_{i,j}$ contains the points $p_i$ and $p_j$ but not the third point. Finally, choose smooth curves $\mathcal{C}_{i,j} \sub \mathcal{S}_{i,j}$ connecting $p_i$ and $p_j$ such that $\mathcal{C}_{i,j}$ and $\mathcal{C}_{j,k}$ intersect in a relatively open subset $\ball_{j} = \mathcal{C}_{i,j} \cap \mathcal{C}_{j,k}$ of the curves. In a slight abuse of notation, we continue to denote by $\ball_j$ and $\mathcal{C}_{i,j}$ the corresponding $\so(3)$-invariant subsets of $\am$.

    \begin{figure}[h!]
    \centering
    \hspace{0cm}
    \input{figs/Monodromy_argument_inkscape.tex}
    \end{figure}

    Since each $\mathcal{S}_{i,j}$ is diffeomorphic to the strip $[0,\pi] \times \R$, it follows from the previous step that each $\mathcal{C}_{i,j}$ is equivariantly diffeomorphic to the sphere $\sph^3$ and under this diffeomorphism, the $\so(3)$-invariant sets $\ball_i \sub \sph^3$ are caps of $\sph^3$. Define the Northern hemisphere $\sph^3_+$ and the Southern hemisphere $\sph^3_-$ of $\sph^3$ by
    \begin{align*}
        \sph_\pm^3 = \set{(x^1,x^2,x^3,x^4) \in \sph^3 \mid \pm x^4 > 0}.
    \end{align*}
    The maps $\mathcal{R}_\pm \colon \sph^3_\pm \to \sph^3_\mp$ defined by reversing the sign of the $x^4$-coordinate are diffeomorphisms, and by restricting the sets $\ball_i$ and $\ball_j$ if necessary, one of the maps $\mathcal{R}_\pm$ restricts to an equivariant diffeomorphism $\psi_{i,j} \colon \ball_i \to \ball_j$.

    We choose an orientation on each $\ball_i \sub \sph^3$ as follows. We pick an orientation on $\ball_1$ so that the action $\so(3) \acts \ball_1 \sub \sph^3 $ is equivalent by an orientation-reserving diffeomorphism $F$ to the representation $\rho_1$ on $\R^3$. Since $\ball_1 \sub \mathcal{C}_{1,2} \supset \ball_2$, we get a unique orientation on $\ball_2$ by choosing the orientation on $\mathcal{C}_{1,2} \approx \sph$ such that $\ball_1 \sub \mathcal{C}_{1,2}$ is an oriented submanifold and restricting this orientation to $\ball_2$. Repeating this procedure for $\ball_2 \sub \mathcal{C}_{2,3}$, we get an orientation on $\ball_3$. In terms of these orientations, the equivariant diffeomorphisms $\psi_{i,j}$ are orientation-reversing. Under the identification by the diffeomorphism $F$, the map $\Psi = \psi_{3,1} \circ \psi_{2,3} \circ \psi_{1,2}$ acts on $\ball_1$ by reversing the sign of one of the coordinates. Moreover we have $\rho_1 = \Psi^{-1} \rho_1 \Psi$. However, any map that commutes with every rotation is a scalar multiple of the identity, which is a contradiction.

    Finally, to show that every non-compact $\am$ can be equivariantly embedded into $\R^4$, it suffices to show that there exists an equivariant embedding $\R \times \sph^3 \to \R^4$. In terms of the spherical coordinates on $\R^4 \setminus \set{0}$, such an embedding is provided by the map $(t,\omega) \mapsto (e^{t},\omega)$ for $\omega \in \sph^3$.
\end{proof}

\subsection{$\so(3)$-symmetric Lorentzian 4-manifolds}
\label{ssec:Spherically_symmetric_Lorentzian_4-manifolds}
Given the classification up to an equivariant diffeomorphism in \Cref{ssec:Diffeomorphism_classification}, the proof of \Cref{thm:B} amounts to simple observations about the action of the isotropy groups.

\begin{theorem}
    \label{thm:Lorentzian_classification}
    Suppose that $(\am, \ametric)$ is a simply connected Lorentzian 4-manifold with an effective smooth action $\so (3) \acts \am$. If the set $\Gamma$ of fixed points is empty, then $\am$ is diffeomorphic to the trivial $\sph^2$-bundle $\R^2 \times \sph^2$, where $\so(3)$ acts on the spheres $\sph^2 \sub \R^3$ by the representation $\rho_1$, or $\am$ is diffeomorphic to the manifold $\lbundle_n$. Moreover, the manifold $\lbundle_n$ does not admit a time-orientable $\so(3)$-invariant metric or an $\so(3)$-invariant metric without closed causal curves.

    If $\Gamma$ is non-empty, then up to the embedding in \Cref{lem:embedding_lemma}, $\abs{\pi_0(\Gamma)} \leq 2$ and either $\abs{\pi_0(\Gamma)} = 1$ and $\am$ is equivariantly diffeomorphic to $\R^4$ carrying the action $\rho_0 \oplus \rho_1$, or $\abs{\pi_0(\Gamma)} = 2$ and $\am$ is equivariantly diffeomorphic to $\R \times \sph^3$, where $\so(3)$ acts on $\sph_3 \sub \R^4$ by rotating the first three coordinates of $\R^4$.

    In the cases where the principal orbit dimension is 2 and $\so(3)$ acts by isometries, the metric $\ametric$ on $\am \setminus \Gamma$ can be written in a corresponding warped product form
    \begin{align*}
        g = g_{\ospace} + r^2 \smetric,
    \end{align*}
    where $\smetric$ is the round metric on the unit sphere $\sph^2$, $g_{\ospace}$ is a Lorentzian metric on $\interior(\ospace)$, and $r \colon \interior(\ospace) \to \R_{>0}$ is a smooth function with a continuous extension to $\ospace$ such that $\set{p \in \ospace \mid r(p) = 0} = \del \ospace$. Moreover, each connected component of $\Gamma$ is a geodesic.
\end{theorem}
 
\begin{proof}
    We start with the diffeomorphism classification. By \Cref{thm:smooth_cohomogeneity-1_classification,thm:smooth_cohomogeneity-2_classification_no_fixed_points,thm:smooth_cohomogeneity-2_classification_fixed_points}, it suffices to show that the manifolds $\sph^2 \times \sph^2$, $\sph^3 \times_{\sph^1} \sph^2$, $\sph^4$, $\lbundle_2 \cup_\psi \pbundle_1$, $\pbundle_2 \cup_\psi \pbundle_2$ and $\lbundle_n \cup_\psi \lbundle_n$ do not admit Lorentzian metrics, and the manifold $\lbundle_n$ does not admit one without closed causal curves. The Euler characteristics satisfy $\chi(\sph^4) = 2$ and
    \begin{align*}
        \chi(\sph^3 \times_{\sph^1} \sph^2) =  \chi(\sph^2 \times \sph^2) = \chi(\sph^2) \times \chi(\sph^2) = 4,
    \end{align*}
    where we used the formula for the Euler characteristic of a fiber bundle and the fact that both $\sph^3 \times_{\sph^1} \sph^2$ and $\sph^2 \times \sph^2$ are $\sph^2$-bundles over $\sph^2$. Moreover, if $\am^{\sph^1}$ denotes the fixed point set of the subgroup $\sph^1 \approx \so(2) \leq \so(3)$ acting on a manifold $\am$, if follows from the Atiyah-Bott localization theorem that $\chi(\am) = \chi(\am^{\sph^1})$. Since the action of $\so(2)$ has fixed points on the sphere $\sph^2 \sub \lbundle_n$, it follows that $\chi(\lbundle_n \cup_\psi \lbundle_n) \neq 0$. Similarly one sees that $\chi(\lbundle_2 \cup_\psi \pbundle_1) \neq 0$ and $\chi(\pbundle_2 \cup_\psi \pbundle_2) \neq 0$. Since the Euler characteristics are nonzero, none of these manifolds admit a Lorentzian metric.

    To show that the manifold $\lbundle_n$ has no Lorentzian metrics without closed causal curves, we first show that the orbits $L(2n,1)$ of $\so(3)$ must be spacelike. If not, there would exist a causal tangent vector $v \in T_p L(2n,1)$ for some $p \in L(2n,1)$. The trajectory of $p$ under a suitable $\so(2)$-subgroup then gives a closed causal curve, a contradiction. Writing $\lbundle_n \setminus \sph^2 = \R \times L(2n,1)$, it follows that for any metric $g$ on $\lbundle_n$ without closed causal curves, the tangent vector to $\R$ must be timelike. Let $\pi \colon \so(3) \times \ball^2 \to \lbundle_n$ be the projection to the associated bundle and write $T(\so(3) \times \ball^2) = H \oplus V$, where $V = \ker(d\pi)$ is the vertical bundle and the map $d\pi \colon H \to T\lbundle_n$ is a bundle isomorphism. Choosing an $\so(2)$-symmetric positive-definite bilinear form $g_V$ on $V$, the bilinear form $\widetilde{g} = g_V + d\pi^*g$ is a Lorentzian metric on $\so(3) \times \ball^2$. The restriction $\widetilde{h}$ of $\widetilde{g}$ to $\ball^2$ is an $\so(2)$-symmetric Lorentzian metric on $\ball^2$. However, the group $\so(2)$ acts by the irreducible representation $\rho_n$ on $T_{(0,0)} \ball^2$, and it follows from a simple calculation that $\widetilde{h}|_{(0,0)}$ must be a constant multiple of the $\so(2)$-invariant Euclidean inner product, which is a contradiction.

    To show that $\mathcal{L}_n$ does not admit a time-oriented $\so(3)$-invariant metric, we note the it does not admit a non-vanishing $\so(3)$-invariant vector field. Indeed, $\mathcal{L}_n$ is a vector bundle over $\sph^2$, and for each $p \in \sph^2$ we can write the tangent space as $T_p \am = T_p\sph^2 \oplus V_p$, where the isotropy group $\so(2)$ of $p$ acts on $T_p\sph^2$ by the irreducible adjoint representation and on $V_p$ by the irreducible representation $\rho_n$.

    We proceed to prove the warped product structure of the metric. Denote by $\ospace$ the orbit space of any of the remaining manifolds so that $\am \setminus \Gamma$ is an $\sph^2$-bundle over $\interior(\ospace)$. For any $p \in \interior(\ospace)$ and any $\omega \in \sph^2$, the isotropy group $\so(3)_{(p,\omega)} = \so(2)$ acts on $T_{(p,\omega)} (\set{p} \times \sph^2)  $ by the irreducible adjoint representation. The previous argument about $\so(2)$-invariant inner products then implies that the symmetry spheres $\set{p} \times \sph^2$ are Riemannian submanifolds. Moreover, the spheres $\set{p}\times \sph^2$ are maximally symmetric, so the induced metric is $r^2 \smetric$ for some function $r \colon \interior(\ospace) \to \R$.

    To construct the metric $g_{\ospace}$, we write
    \begin{align*}
        T(\interior(\ospace) \times \sph^2) = T \interior(\ospace) \oplus T \sph^2
    \end{align*}
    as vector bundles. For any $p \in \interior(\ospace)$ and any vector fields $X,Y$ on $\interior(\ospace)$, we define
    \begin{align*}
        g_{\ospace}(X,Y)|_p = \ametric(X \oplus 0 , Y \oplus 0)|_{(p,N)},
    \end{align*}
    where $N \in \sph^2$ is the North pole. 

    To show that $T\interior(\ospace)$ is orthogonal to $T\sph^2$, pick $p \in \interior(\ospace)$ and $\omega \in \sph^2$. Since $\so(3)$ acts transitively on $T_\omega \sph^2$ by the differential of the symmetry transformations, we have in particular that $\ametric(v,w)|_{(p,\omega)} = \ametric(v,-w)|_{(p,\omega)}$ for any $v \in T_p \interior(\ospace)$ and $w \in T_\omega \sph^2$. This implies that $\ametric = g_{\ospace} + r^2 \smetric$, and since $\ametric$ is smooth, $r$ is a smooth function.

    Finally, the set of fixed points of a family of isometries is a union of totally geodesic submanifolds \cite[Proposition 5.6.5]{Petersen_Riemannian_2016}, so it follows that the 1-dimensional submanifold $\Gamma$ is a union of geodesics.
\end{proof}

\section{A global version of Birkhoff's theorem}
\label{sec:A_lobal_version_of_Birkhoff's_theorem}
In this section we apply the classification of simply connected $\so(3)$-symmetric spacetimes from \Cref{ssec:Spherically_symmetric_Lorentzian_4-manifolds} to prove \Cref{thm:A1,thm:A,thm:A3} from the introduction. We start by briefly reviewing the Schwarzschild family of spacetimes $(\sm,\sg)$ and the local version of Birkhoff's theorem. The case of non-simply connected spacetimes is then considered in \Cref{ssec:notes_on_the_non-simply_connected_case}.

\subsection{Simply connected vacuum spacetimes}
\label{ssec:simply_connected_vacuum_spacetimes}

For a parameter $\smass \in \R$, we define the Schwarzschild spacetime $(\sm,\sg)$ as follows.

\begin{itemize}
    \item If $\smass > 0$, we define
        \begin{align*}
            \sm &= \ospace \times \sph^2 \\
            \sg &= \frac{32\smass^3}{r} e^{-\frac{r}{2\smass}}(-dT^2 +  dR^2) + r^2 \smetric,
        \end{align*}
        where $\ospace = \set{(T,R) \in \R^2 \mid T^2-R^2 <1}$ and $r$ is defined by
        \begin{align*}
            T^2-R^2 = \pare*{1-\frac{r}{2\smass}}e^{\frac{r}{2\smass}}.
        \end{align*}The coordinates $(T,R)$ are known as the Kruskal coordinates.
    \item If $\smass = 0$, we define $\sm = \R^4$, and $\sg$ is the flat metric, i.e.,
        \begin{align}
            \label{eq:Minkowski_metric}
            \sg = -dt^2 + g_{\R^3}.
        \end{align}
    \item If $\smass < 0$, we define
        \begin{align}
            \sm &= (-\infty,\infty)_t \times (0,\infty)_r \times \sph^2 \notag \\
            \sg &= -\pare*{1-\frac{2\smass}{r}} dt^2 + \pare*{1-\frac{2\smass}{r}}^{-1}dr^2 + r^2 \smetric. \label{eq:Schw_coord_metric}
        \end{align}
\end{itemize}

We note that for $\smass \leq 0$, the coordinate vector field $\del_t$ is a global Killing field. For $\smass > 0$, the same is true within each of the four coordinate regions $\set{\pm T > 0, \pm R > 0}$, which can be covered by coordinates $(-\infty,\infty)_t \times I_r \times \sph^2$, where $I = (0,2\smass)$ or $I = (2 \smass ,\infty)$. Moreover, the Killing field defined by $\del_t$ in each of the coordinate regions extends to a global Killing field on $\sm$ with the bifurcation sphere $(0,0) \times \sph^2$ as the only zero. We call the elements of $\isog(\sm)$ generated by $T$ \emph{time-translations}. For more information about the Schwarzschild family of spacetimes, see e.g. \cite[Chapter 6]{Wald_General_1984}.

The following local version of Birkhoff's theorem serves as the base of our proof of the global version. For the sake of completeness and later applications of the proof below, we include a version that follows \cite[Theorem 3.1]{Dafermos_ETH_2013} very closely.

\begin{theorem}
    \label{thm:Birkhoff_local}
    Let $(\am, \ametric)$ be a connected 4-dimensional Lorentzian manifold such that $\am \approx \ospace \times S$, where $\ospace \sub \R^2$ and $S \sub \sph^2$ are open submanifolds. Moreover, suppose that the metric $\ametric$ can be written in a corresponding warped product form
    \begin{align*}
        \ametric = g_\ospace + r^2 \smetric,
    \end{align*}
    where $r \colon \ospace \to \R_{>0}$ is a smooth function. If $\riccit(g) = 0$, then $(\am, \ametric)$ is locally isometric to a member $(\sm,\sg)$ of the Schwarzschild family in the sense that for every $p \in \am$, there exists a neighborhood of $p$ of the form $U \times S$ that is isometric to an open subset of the spacetime $(\sm,\sg)$.
\end{theorem}
\begin{remark}
    In particular, we assume that the isometric $\so(3)$-action has no fixed points. We will return to this issue in \Cref{thm:Birkhoff_global} below.
\end{remark}
\begin{proof}
    Given a point $p \in \ospace$, there exists a neighborhood $U$ of $p$ with coordinates $(u,v)$ such that the metric $g_\ospace$ of the $1+1$-dimensional Lorentzian manifold $\ospace$ has the form $g_\ospace = -\Omega^2(u,v) dudv$ for a nonvanishing smooth function $\Omega$, see e.g. \cite[p. 222]{Lee_Introduction_2019}. A lengthy computation shows that the condition $\riccit(g)=0$ for the metric
    \begin{align*}
        g = -\Omega^2(u,v)dudv + r^2(u,v)\smetric
    \end{align*}
    is equivalent to
    \begin{align}
        & \del_u \del_v \log(\Omega^2) = \frac{\Omega^2}{2r^2} + \frac{2 \del_u r \del_v r}{r^2} \label{eq:wave_r} \\
        & \del_u \del_v (r) = -\frac{\Omega^2}{4r} - \frac{\del_u r \del_v r}{r} \label{eq:wave_Omega} \\
        & \del_u \pare*{\frac{\del_u r}{\Omega^2}} = 0 \label{eq:Raychaudhuri_u} \\
        & \del_v \pare*{\frac{\del_v r}{\Omega^2}} = 0. \label{eq:Raychaudhuri_v}
    \end{align}
    Moreover, \eqref{eq:wave_r} implies that the Hawking mass $\hmass$ defined by
    \begin{align}
        \label{eq:Hawking_mass}
        \hmass = \frac{r}{2}\pare*{1-\abs{\nabla r}_g^2} = \frac{r}{2}\pare*{1+\frac{4 \del_u r \del_v r}{\Omega^2}}
    \end{align}
    satisfies $\del_u m = 0 = \del_v m$. In particular, since $\hmass$ is locally constant and $\am$ is connected, the function $\hmass$ is constant on $\am$.

    By restricting $U$ if necessary, we can take $U$ to be the coordinate domain $(-\varepsilon,\varepsilon)^2$. Moreover, taking $\del_v$ and $\del_u$ derivatives of \eqref{eq:wave_r}--\eqref{eq:wave_Omega} and applying \eqref{eq:Raychaudhuri_u}--\eqref{eq:Raychaudhuri_v} shows that if \eqref{eq:Raychaudhuri_u}--\eqref{eq:Raychaudhuri_v} hold on $\set{u=0} \cup \set{v=0}$ and \eqref{eq:wave_Omega}--\eqref{eq:wave_r} are satisfied in $U$, then \eqref{eq:Raychaudhuri_u}--\eqref{eq:Raychaudhuri_v} hold in all of $U$. Hence, given the values of $\Omega^2$ and $r^2$ on $\set{u=0} \cup \set{v=0}$ subject to \eqref{eq:Raychaudhuri_u}--\eqref{eq:Raychaudhuri_v}, the solution of the semilinear hyperbolic system \eqref{eq:wave_Omega}--\eqref{eq:wave_r} is determined in a neighborhood of $p$, which we can assume to be of the form $(-\varepsilon,\varepsilon)^2$ by restricting further if necessary.

    We proceed to explaining our gauge choice. By changing to coordinates $\widetilde{u}=\widetilde{u}(u)$ and $\widetilde{v} = \widetilde{v}(v)$ such that $\Omega^2 \frac{\del u}{\del \widetilde{u}}  \frac{\del v}{\del\widetilde{v}} = 1$ on $(-\varepsilon,\varepsilon)^2$, we can set $\Omega^2 = 1$ on $(-\varepsilon,\varepsilon)^2$. It then follows from \eqref{eq:Raychaudhuri_u}--\eqref{eq:Raychaudhuri_v} that $\del_u r$ is a constant on $\set{u=0}$ and $\del_v r$ is a constant on $\set{v=0}$. Hence, the solution is determined in $(-\varepsilon,\varepsilon)^2$ by $\big(r(p),\del_u r(p), \del_v r(p)\big)$. Finally, by choosing a suitable $\al \in \R$ and changing to coordinates $\widetilde{u} = e^\al u$ and $\widetilde{v} = e^{-\al} v$, we can set $\del_u r (p) = \pm 1$ while retaining $\Omega^2 = 1$, unless $\del_u r(p) = 0$. In this latter case we can set $\del_v r(p) = \pm 1$ unless $\del_v r(p) = 0$, in which case we impose no further gauge choices.

    Since the Hawking mass $\hmass$ of the Schwarzschild spacetimes $(\sm,\sg)$ satisfies $\hmass = \smass$, the manifold $(\am,\ametric)$ is locally isometric to at most one $(\sm,\sg)$. To show that $(\am,\ametric)$ is locally isometric to some $(\sm,\sg)$, it suffices to show that for any point $(a,b,c)$ in the sets
    \begin{align*}
        A = \R_{>0} \times \set{\pm 1} \times \R \quad \text{and} \quad B = \R_{>0} \times \set{0} \times \set{\pm 1,0},
    \end{align*}
    one can find $\smass \in \R$ and a point $q \in \sm$ such that
    \begin{align*}
        r(q) = a, \quad \del_u r(q) = b \quad \text{and} \quad \del_v r(q) = c, 
    \end{align*}
    where $u$ and $v$ are null coordinates in a neighborhood of $q \in \sm$ satisfying the gauge conditions above. Indeed, we can then solve \eqref{eq:wave_r}--\eqref{eq:Raychaudhuri_v} in the neighborhood $(-\varepsilon,\varepsilon)^2\times \sph^2$ of $p \in \am$, and by restricting the neighborhoods of $p$ and $q$ if necessary, the identity map in these coordinates gives the desired isometry. We now cover the possible values of $\smass$ case by case.
    
    \smallskip \noindent
    \emph{Case \rm I: $\smass > 0$.}
    In terms of the null coordinates $U =T-R$ and $V=T+R$ obtained from the Kruskal coordinates $(T,R)$, we have
    \begin{align}
        &g = -\frac{32\smass^3}{r}e^{-\frac{r}{2\smass}} dU dV + r^2 \smetric \notag \\
        &UV = \pare*{1-\frac{r}{2\smass}} e^{\frac{r}{2\smass}}. \label{eq:r_in_term_of_null}
    \end{align}
    We first consider the case where $U \neq 0$ and $V \neq 0$. Rescaling the coordinates such that
    \begin{align*}
        \frac{\del U}{\del \widetilde{U}} = \frac{r e^{\frac{r}{2\smass}}}{4 \smass^2 \abs{V}}, \qquad \frac{\del V}{\del \widetilde{V}}  = \frac{\abs{V}}{8 \smass},
    \end{align*}
    we get $g = -d\widetilde{U} d\widetilde{V} + r^2 \smetric$, and taking the $\del_{\widetilde{U}}$ and $\del_{\widetilde{V}}$ derivatives of \eqref{eq:r_in_term_of_null}, we get
    \begin{align}
        \label{eq:v-derivatives_positive_M}
        \del_{\widetilde{V}} r = -\frac{1}{4} \text{sgn}(U) \abs*{1-\frac{2\smass}{r}}
    \end{align}
    and $\del_{\widetilde{U}}r = \pm 1$, where the sign is negative in regions I and II and positive in regions III and IV, see the figure below.
    \begin{figure}[h]
        \centering
        \hspace{30mm}
        \input{figs/Schwarzschild_in_Kruskal_coords_inkscape.tex}
    \end{figure}
    Denoting $\mathcal{C} = \set{V=0}$ and $\underline{\mathcal{C}} = \set{U=0}$, and further denoting $\mathcal{C}_\pm = \set{U \in \mathcal{C} \mid \pm U > 0}$ and $\underline{\mathcal{C}}_\pm = \set{V \in \underline{\mathcal{C}} \mid \pm V > 0}$, we can read off from \eqref{eq:v-derivatives_positive_M} and the analogous equations for $U=0$ and $V = 0$ the following values of the pair $(\del_{\widetilde{U}}r, \del_{\widetilde{V}} r)$.
    \begin{alignat*}{5}
        &\mathrm{I}:\:   &\pare*{-1,\frac{1}{4}\pare*{1-\frac{2\smass}{r}}}, \: &r\in(2\smass, \infty) &\qquad \quad &\underline{\mathcal{C}}_+: &\: &(-1,0), \: &r=2\smass \\
        &\mathrm{II}:\:  &\pare*{-1,\frac{1}{4}\pare*{1-\frac{2\smass}{r}}}, \: &r\in(0,2\smass)       &\qquad \quad &\underline{\mathcal{C}}_-: &\: &(1,0),  \: &r=2\smass \\
        &\mathrm{III}:\: &\pare*{1,\frac{1}{4}\pare*{-1+\frac{2\smass}{r}}}, \: &r\in(0,2\smass)       &\qquad \quad &\mathcal{C}_+:             &\: &(0,-1), \: &r=2\smass \\
        &\mathrm{IV}:\:  &\pare*{1,\frac{1}{4}\pare*{-1+\frac{2\smass}{r}}}, \: &r\in(2\smass,\infty)  &\qquad \quad &\mathcal{C}_-:             &\: &(0,1),  \: &r=2\smass \\
        &                &                                                      &                      &             &\mathcal{C} \cap \underline{\mathcal{C}}: &\: &(0,0), \: &r=2\smass
    \end{alignat*}
    For $\smass>0$, this covers the set $B$ and the subset $A_1 = \set{(a,b,c) \in A \mid b=-1,\: c<1/4 \text{ or } b=1, \: c<-1/4}$.
    
    \smallskip \noindent
    \emph{Case \rm {II}: $\smass = 0$.}
    In terms of the coordinates $(t,r)$, where $r$ is the radial coordinate on $\R^3$, define the null coordinates $u = t-r$ and $v= t+r$. In these coordinates, we have $g = -dudv + r^2 \smetric$, and in the rescaled coordinates $\widetilde{u}=\pm \frac{1}{2}u$ and $\widetilde{v} = \pm2v$, we get $\del_{\widetilde{u}}r = \mp 1$ and $\del_{\widetilde{v}}r = \pm \frac{1}{4}$. This covers the subset $A_2 = \set{(a,b,c) \in A \mid b = \mp 1, \: c = \pm 1/4}$.
    
    \smallskip \noindent
    \emph{Case \rm {III}: $\smass < 0$.}
    Starting with the coordinates $(t,r)$, we define the Regge-Wheeler tortoise coordinate $r^*$ such that $\frac{d r}{d r^*} = 1-\frac{2\smass}{r}$ and the corresponding null coordinates $u = t-r^*$ and $v = t+r^*$. Rescaling the null coordinates so that
    \begin{align*}
        \frac{\del u}{\del \widetilde{u}} = -2\pare*{1-\frac{2\smass}{r}}^{-1}, \qquad \frac{\del v}{\del \widetilde{v}} = \frac{1}{2},
    \end{align*}
    the metric becomes $g = -d\widetilde{u} d\widetilde{v} + r^2 \smetric$, and we get $\del_{\widetilde{u}} r = -1$ and $\del_{\widetilde{v}}r = \frac{1}{4}\pare*{1-\frac{2\smass}{r}}$. Together with the time reversal $u \mapsto -u$, $v \mapsto -v$, we thus cover the subset $$A_3 = \set{(a,b,c) \in A \mid b=-1,\: c>1/4 \text{ or } b=1,\: c<-1/4}.$$

    The proof now follows from the fact that $A = A_1 \cup A_2 \cup A_3$.
\end{proof}

Before proceeding to the proof of the global result, we make the following observation that follows directly from the proof of \Cref{thm:Birkhoff_local}.

\begin{remark}
    \label{rmk:freedom_in_Birkhoff}
    Given a point $p \in \am$, the isometry $\phi \colon U \to \sm$ from a neighborhood $U$ of $p$ given by \Cref{thm:Birkhoff_local} is not unique, but up to restricting to a smaller neighborhood, it is uniquely determined by $\phi(p)$. In particular, given another choice of isometry $\psi \colon V \to \sm$ from a neighborhood $V$ of $p$ in \Cref{thm:Birkhoff_local}, there exists a time-translation $\mathcal{T} \in \isog(\sm)$ such that $\psi|_{U \cap V} = \mathcal{T} \circ \phi|_{U \cap V}$.
\end{remark}

To rule out behavior discussed at the end of \Cref{ssec:Birkhoff_theorem}, we introduce the following condition that acts as a substitute for completeness in the proof of \Cref{thm:Birkhoff_global} below.

\begin{definition}[Curve condition]
    \label{def:Curve_condition}
    Suppose that $(\am, \ametric)$ is a simply connected 4-dimensional $\so(3)$-symmetric vacuum spacetime with a 2-dimensional orbit space $\ospace$. Let $r \colon \ospace \to \R_{\geq 0}$ be the area-radius function from \Cref{thm:Lorentzian_classification} and let $\smass \in \R$ be the Hawking mass of $(\am, \ametric)$ from \Cref{eq:Hawking_mass}. We say that $(\am, \ametric)$ satisfies the \emph{Curve condition} if for every connected component $\mathcal{K}$ of the set $\set{r \neq 2\smass} \sub \ospace$ and for any distinct points $p$ and $q$ in $\mathcal{K}$ with $r(p) = r(q)$ we have
            \begin{align*}
                \int_\gamma \frac{\hodge dr}{1-\frac{2\smass}{r}} \neq 0,
            \end{align*}
            where $\gamma \sub \mathcal{K}$ is any smooth curve connecting $p$ and $q$, and $\hodge \colon \Omega(\am) \to \Omega(\am)$ is the Hodge star operator acting on the space $\Omega(\am)$ of smooth 1-forms on $\am$.
\end{definition}

Given the classification of $\so(3)$-symmetric Lorentzian 4-manifolds in \Cref{thm:Lorentzian_classification}, \Cref{thm:A} follows by an analytic continuation argument from the local result. We start by reviewing the standard terminology, see e.g. \cite[pp. 345-349]{Lee_Introduction_2019} for more information. Given a Lorentzian manifold $(\am,\ametric)$, a continuous curve $\gamma \colon [0,1] \to \am$ and an isometry $\phi_0 \colon U_0 \to \sm$ from a neighborhood $U_0$ of $\gamma(0)$ to $\sm$, an \emph{analytic continuation of} $\phi_0$ \emph{along} $\gamma$ is a family of isometries $\phi_i \colon U_i \to \am$ for $1 \leq i \leq N < \infty$ such that $U_i \cap U_{i+1} \neq \emptyset$, $\phi_i|_{U_i \cap U_{i+1}} = \phi_{i+1}|_{U_i \cap U_{i+1}}$ and $\gamma \sub \cup_{i=1}^N U_i$.

\begin{theorem}
    \label{thm:Birkhoff_global}
    Suppose that $(\am, \ametric)$ is a simply connected 4-dimensional $\so(3)$-symmetric vacuum spacetime, i.e., $\so(3) \leq \isog(\am)$ and $\riccit(\ametric)=0$. Moreover, assume that one of the following conditions holds.
    \begin{itemize}
        \item The spacetime $(\am,\ametric)$ is time-orientable.
        \item The spacetime $(\am, \ametric)$ contains no closed causal curves.
        \item The orbits of the action $\so(3) \acts \am$ are at most 2-dimensional.
    \end{itemize}
    Then there exists a smooth map $\phi \colon \am \to \sm$ for some $\smass \in \R$ that is a local isometry. If there exists a time-orientation on $\am$, the map $\phi$ can be chosen to be time-orientation preserving. Moreover, each connected component of $\set{r \neq 2 \smass} \sub \am$ is isometric to an open submanifold of one of the Schwarzschild spacetimes $(\sm,\sg)$ if and only if $(\am,\ametric)$ satisfies the Curve condition in \Cref{def:Curve_condition}. If $\smass = 0$ and the Curve condition holds, the manifold $(\am, \ametric)$ is isometric to an open submanifold of $(\sm,\sg)$ for $\smass = 0$.
\end{theorem}

\begin{remark}
    In particular, the curve condition is enough for a global isometry if $\smass \leq 0$.
\end{remark}

\begin{proof}
    \emph{Step 1: Existence of the local isometry $\phi$ in $\am \setminus \Gamma$.}
    By \Cref{thm:Lorentzian_classification}, $(\am, \ametric)$ is equivariantly diffeomorphic to an open subset of $\R^4$, $\R^2 \times \sph^2$ or $\R \times \sph^3$, and in each case, $\am \setminus \Gamma$ is equivariantly diffeomorphic to the trivial $\sph^2$-bundle $\basem \times \sph^2$ over a simply connected base $\basem \sub \R^2$. By \Cref{thm:Lorentzian_classification,thm:Birkhoff_local}, there exists an $\smass \in \R$ such that $(\am, \ametric)$ is locally isometric to $(\sm, \sg)$.

    Choose $p \in \am$ and let $\phi_0 \colon U_0 \to \sm$ be an isometry provided by \Cref{thm:Birkhoff_local}, where $U_0$ is a neighborhood of $p$. We prove that $\phi_0$ can be analytically continued along any path $\gamma \colon [0,1] \to \am$. For every $q \in \gamma$, let $U_q$ and $\phi_q$ be a neighborhood of $q$ and an isometry from $U_q$ into $\sm$ provided by \Cref{thm:Birkhoff_local}. Since $\gamma$ is compact, there exists a finite subset $\set{U_i}_{i=1}^N$ of $\set{U_q}_{q \in \gamma}$ such that $\gamma \in \cup_{i=0}^N U_i$. By relabeling the elements if necessary, we can assume that $U_i \cap U_{i+1} \neq \emptyset$. It follows from \Cref{rmk:freedom_in_Birkhoff} that there exists a time translation $\mathcal{T}$ such that $\phi_0|_{U_0 \cap U_1} = \mathcal{T} \circ \phi_1|_{U_0 \cap U_1}$. Indeed, if $q \in U_0 \cap U_1$, then there exist neighborhoods $V_0$ and $V_1$ of $q$ such that $\phi_0|_{V_0}$ and $\phi_1|_{V_1}$ are isometries given by \Cref{thm:Birkhoff_local}, and thus there exists a time-translation $\mathcal{T}$ such that $\phi_0|_{V_0 \cap V_1} = \mathcal{T} \circ \phi_1|_{V_0 \cap V_1}$. Since a local isometry is determined by its value and the value of its differential at a single point, it follows that $\phi_0|_{U_0 \cap U_1} = \mathcal{T} \circ \phi_1|_{U_0 \cap U_1}$. Repeating the same argument for each $\phi_i$ then gives the desired analytic continuation.

    Given a point $q \in \am$, it follows from the monodromy theorem (see e.g. \cite[Theorem 12.2]{Lee_Introduction_2019}) that analytic continuations along any two paths from $p$ to $q$ agree in a neighborhood of $q$ since $\am$ is simply connected. Hence, defining the map $\phi \colon \am \to \sm$ by analytic continuation of $\phi_0$ gives a well defined smooth map that is a local isometry by construction. Moreover, if $\phi_0$ preserves time orientation, so does $\phi$.

    \smallskip \noindent
    \emph{Step 2: Injectivity of $\phi$.}
    Assume now that the Curve condition holds. We consider a connected component $\mathcal{K} \sub \interior(\ospace)$ of the set $\set{r \neq 2 \smass} \sub \ospace$, that always satisfies $\mathcal{K} \cap \del \ospace = \emptyset$. A direct computation using the local isometry to $(\sm,\sg)$ from \Cref{thm:Birkhoff_local} shows that the 1-form $\eta = \pare{1-\frac{2\smass}{r}}^{-1} \hodge dr$ on $\mathcal{K}$ satisfies $d \eta = 0$. It follows from \Cref{thm:Birkhoff_local} that the set $\set{r = 2 \smass} \sub \ospace$ is a union of smooth curves that partition $\ospace$ into simply connected components. Since $\pi_1(\mathcal{K}) = 0$, it follows from de Rham's theorem and standard topological arguments that there exists a smooth function $\tau \colon \mathcal{K} \to \R$ such that $d \tau = \eta$. Moreover, it follows from a short computation that $d \tau = \pm \phi^* dt$, where $t$ is the coordinate function on $\sm$ from \eqref{eq:Minkowski_metric} and \eqref{eq:Schw_coord_metric}, and we think of the $\so(3)$-equivariant map $\phi$ as a map between the orbit spaces. Since the manifold $\mathcal{K}$ is connected, we thus have $\tau = \pm t \circ \phi + C$ for some $C \in \R$. Unpacking the curve condition, we have that if $p$ and $q$ are points of $\am$ with $r(p)=r(q)$, we have
    \begin{align*}
        \tau(p) - \tau(q) = \pm \int_\gamma \frac{\hodge dr}{1-\frac{2\smass}{r}} \neq 0,
    \end{align*}
    where $\gamma$ is any smooth curve in $\mathcal{K}$ connecting $p$ and $q$. Hence, it follows that $\phi(p) \neq \phi(q)$, and we thus have that $\phi$ is injective.

    This argument also shows that the curve condition is necessary.

    \smallskip \noindent
    \emph{Step 3: Extension to $\Gamma$.}
    Assume that $\Gamma \neq \emptyset$. Choose a point $p \in \Gamma \sub \am$ and take a sequence $(p_k)$ such that $p_k \to p$. By \Cref{thm:Lorentzian_classification} we have $\Gamma = \set{q \in \am \mid r(q)=0}$, and the Kretschmann scalar $K=R_{\al \be \gamma \delta} R^{\al \be \gamma \delta}$ of $(\sm,\sg)$ satisfies $K=K(r) = \frac{48M^2}{r^6}$. The metric $\ametric$ on $\am$ is smooth, so we must have that $\smass = 0$. Hence, we have that $\am \setminus \Gamma$ is isometric to an open submanifold of $\sm \setminus \Gamma$, where $\Gamma$ denotes the set of fixed points of the $\so(3)$-action on either $\am$ or $\sm$. Extending the isometry to cover the submanifold $\Gamma$ of positive codimension, we have that $(\am,\ametric)$ is isometric to an open submanifold of $(\sm,\sg)$ for $\smass = 0$.
\end{proof}

In order to remove the restriction to a connected component of the set $\set{r \neq 2 \smass} \sub \am$ in \Cref{thm:Birkhoff_global} when $\smass > 0$, we make an almost tautological observation that, however, is phrased entirely in terms of the manifold $(\am,\ametric)$. We start by defining two optical functions in each connected component $\mathcal{K}_i$ of $\set{r \neq 2\smass} \sub \ospace$. Let $\tau \colon \mathcal{K}_i \to \R$ be the function constructed in \Cref{thm:Birkhoff_global}, let $r \colon \ospace \to \R_{>0}$ be the area-radius from \Cref{thm:Lorentzian_classification}, and define smooth functions $u,v \colon \mathcal{K}_i \to \R$ by $u=\tau + r$ and $v = \tau - r$. Moreover, define the subsets
\begin{alignat*}{2}
    \ospace_{\pm \pm} = \set*{p \in \bigcup_i \mathcal{K}_i  \biggm| \pm \nabla u|_p r > 0 \text{ and } \pm \nabla v|_p r > 0}
\end{alignat*}
of $\ospace$, where the two subscripts of $\ospace_{\pm \pm}$ correspond to the signs of $\nabla u |_p r$ and $\nabla v|_p r$, respectively. It follows from \Cref{thm:Birkhoff_global} that each $\ospace_{\pm \pm}$ is a union of the sets $\mathcal{K}_i$.

\begin{theorem}
    \label{thm:Birkhoff_global_no_restriction}
    Suppose that $(\am, \ametric)$ is a simply connected 4-dimensional $\so(3)$-symmetric vacuum spacetime such that $(\am,\ametric)$ is time-orientable, the orbits of the action $\so(3) \acts \am$ are at most 2-dimensional or the manifold has no closed causal curves. Moreover, assume that the Hawking mass $\smass$ of $(\am,\ametric)$ in \Cref{eq:Hawking_mass} satisfies $\smass > 0$ and that $(\am, \ametric)$ satisfies the Curve condition. If each $\ospace_{\pm \pm}$ is connected, then $(\am,\ametric)$ is isometric to an open subset of one of the Schwarzschild spacetimes $(\sm, \sg)$.
\end{theorem}
\begin{proof}
    By \Cref{thm:Birkhoff_global}, the local isometry $\phi$ restricts to an isometry on each $\ospace_{\pm \pm}$, and it follows from the construction of $\phi$ that the sets $\phi(\ospace_{\pm \pm})$ are disjoint. Finally, it follows from \Cref{thm:Birkhoff_local} that $\phi$ restricts to an isometry in a neighborhood of each $p \in \set{r \neq 2 \smass}$, so $\phi$ is injective. 
\end{proof}

\begin{remark}
    It is not hard to see that the condition on $\ospace_{\pm\pm}$ is not sharp in the sense that there exist simply connected subsets of $\sm$ for $\smass > 0$ such that one of the sets $\ospace_{\pm\pm}$ has more than one connected component. To formulate a sharp condition, one could exponentiate the optical functions $u$ and $v$ to construct a Kruskal-type time function by keeping track of the components of $\set{r = 2 \smass}$. However, in order to keep the presentation relatively simple, we will not write this down formally.
\end{remark}

If we assume the spacetime to be globally hyperbolic, the global Birkhoff theorem holds under very simple assumptions.

\begin{theorem}
    \label{thm:Birkhoff_global_globally_hyperbolic}
    Suppose that $(\am, \ametric)$ is a simply connected 4-dimensional $\so(3)$-symmetric vacuum spacetime, i.e., $\so(3) \leq \isog(\am)$ and $\riccit(\ametric)=0$. Moreover, suppose that $(\am, \ametric)$ is globally hyperbolic, i.e., there exists a spacelike hypersurface $\Sigma \sub \am$ such that every inextendible causal curve in $\am$ meets $\Sigma$ exactly once. Then $(\am,\ametric)$ is an open submanifold of one of the Schwarzschild spacetimes $(\sm,\sg)$ for some $\smass \in \R$.
\end{theorem}
\begin{proof}
    We first note that there are no closed causal curves since $(\am,\ametric)$ is globally hyperbolic, so the assumptions of \Cref{thm:Birkhoff_global} hold. Moreover, the local isometry $\phi$ in \Cref{thm:Birkhoff_global} must be injective on $\Sigma$. Indeed, $\phi(\Sigma)$ is an immersed spacelike hypersurface since $\phi$ is a local isometry, and if $\phi$ is not injective on $\Sigma$, $\phi(\Sigma)$ intersects itself. However, there are no such self-intersecting spacelike hypersurfaces in $\sm$, so $\phi|_\Sigma$ must be injective.

    Towards a contradiction, assume that there exist distinct points $p_1$ and $p_2$ in $\am \setminus \Sigma$ such that $\phi(p_1) = \phi(p_2) \eqqcolon q$. Let $\gamma \sub \phi(\am)$ be a maximal timelike geodesic in $\phi(\am)$ such that $\gamma(0) = q$ and let $\gamma_1$ and $\gamma_2$ be the maximal geodesics in $\am$ such that $\gamma_i(0) = p_i$ and $\dot{\gamma}_i(0) = \phi^*\dot{\gamma}(0)$. Since local isometries map geodesics to geodesics, it follows that $\phi \circ \gamma_1 = \gamma = \phi \circ \gamma_2$, and since $\Sigma$ is a Cauchy hypersurface, $\gamma_1$ and $\gamma_2$ each intersect $\Sigma$ at precisely one point. We denote these intersection points by $\widetilde{p}_1$ and $\widetilde{p_2}$, respectively. Since $\phi|_\Sigma$ is injective and $\phi(\widetilde{p}_1) = \phi(\widetilde{p}_2)$, it follows that $\widetilde{p}_1 = \widetilde{p}_2$. However, since $p_1 \neq p_2$ we must have $\dot{\gamma}_1|_{\widetilde{p}_1} \neq \dot{\gamma}_2|_{\widetilde{p}_1}$. However, this is a contradiction since $\phi \circ \gamma_1 = \phi \circ \gamma_2$ and $\phi$ restricts to an isometry in a neighborhood of $\widetilde{p}_1$.
\end{proof}

We conclude the section by giving another alternative to the Curve condition that is sufficient (and necessary) for the conclusion of \Cref{thm:Birkhoff_global}.

\begin{corollary}
    \label{cor:Birkhoff_global_proper_map}
    Suppose that $(\am, \ametric)$ is a simply connected 4-dimensional $\so(3)$-symmetric vacuum spacetime such that the orbits of the action $\so(3) \acts \am$ are at most 2-dimensional or the manifold has no closed causal curves, and let $\phi \colon \am \setminus \Gamma \to \sm \setminus \Gamma$ be the local isometry given by \Cref{thm:Birkhoff_global}. If $\phi$ is a proper map onto its image, i.e., for any compact $K \sub \phi(\am \setminus \Gamma)$, the preimage $\phi^{-1}(K) \sub \am \setminus \Gamma$ is also compact, then $(\am,\ametric)$ is isometric to an open submanifold of one of the Schwarzschild spacetimes $(\sm,\sg)$.
\end{corollary}

\begin{proof}
    We note that it is enough to show that $\am \setminus \Gamma$ is isometric to an open subset of a Schwarzschild spacetime since the isometry can then be extended to $\Gamma$ as in \Cref{thm:Birkhoff_global}.

    It follows from \Cref{thm:Birkhoff_local} that $\phi$ is a local diffeomorphism, and since proper local diffeomorphisms are covering maps by Hadamard's global inverse function theorem (see e.g. \cite[Lemma 2]{Ho_Note_1975} for a short proof of a purely topological version), it follows that $\am$ is the universal cover of $\phi(\am)$. Hence, it suffices to prove that $\phi(\am)$ is simply connected. In a slight abuse of notation, we can think of the map $\phi$ as a map between the orbit spaces. Since $\phi(\ospace)$ is an open submanifold of $\R^2$, it follows that $\phi(\ospace)$ is homotopy equivalent to a bouquet of circles. In particular, the fundamental group of $\phi(\ospace)$ is free. Since the number of sheets in the covering $\phi \colon \ospace \to \phi(\ospace)$ is equal to $\abs{\pi_1(\phi(\ospace))}$, which has to be finite since $\phi$ is a proper map, we get that $\pi_1(\phi(\ospace))$ is a finite free group, i.e., $\pi_1(\phi(\ospace))=0$. This implies that $\phi(\am)$ is simply connected.
\end{proof}

\subsection{Notes on the non-simply connected case}
\label{ssec:notes_on_the_non-simply_connected_case}

We start by defining two non-simply connected analogues of the Schwarzschild family of spacetimes.
\begin{itemize}
    \item \emph{$\R\pp^2$ Schwarzschild:} Let $A \colon \sph^2 \to \sph^2$ be the antipodal map. For $\smass \in \R$, we denote by $(\smp,\sgp)$ the spacetime $(\sm,\sg)/A$ obtained by identifying the antipodal points on the symmetry spheres in the corresponding Schwarzschild spacetime $(\sm,\sg)$. For $\smass = 0$, we exclude the set $\Gamma \sub \sm$ of fixed points of the action $\so(3) \acts \sm$.
    \item \emph{$\R \pp^3$ geon:} For $\smass > 0$, denote by $\mathcal{R} \colon \sm \to \sm$ the diffeomorphism defined by $$\mathcal{R}(T,R,\omega) = (T,-R,A\omega),$$ where $\omega$ denotes a point in $\sph^2$ and $(T,R)$ are the Kruskal coordinates from \Cref{ssec:simply_connected_vacuum_spacetimes}. We define $(\rpgm,\rpgg)$ to be the manifold $(\sm,\sg)/\mathcal{R}$ obtained by identifying the points of $\sm$ by $\mathcal{R}$.
\end{itemize}

It turns out that the manifolds $(\sm,\sg)$, $(\smp,\sgp)$ and $(\rpgm,\rpgg)$ serve as building blocks of all $\so(3)$-symmetric vacuum spacetimes with at most 2-dimensional $SO(3)$-orbits in the sense that each such spacetime can be obtained from one of these manifolds by making suitable identifications that are compatible with the $\so(3)$-action. To state our result, we introduce the following notation. If $\mathcal{F}$ is a fiber bundle with fiber $\orb$ over a base $\ospace$, we have a submanifold $\basem \sub \ospace$ with boundary components $X \sub \basem$ and $Y \sub \basem$, and $F \colon \mathcal{F}|_X \to \mathcal{F}|_Y$ is a diffeomorphism mapping fibers to fibers, we denote by $\mathcal{F}_{\basem,F}$ the $\orb$-bundle obtained by gluing $\mathcal{F}|_\basem$ along the diffeomorphism $F$. A similar notation is used when we identify more than one pair of boundary components.

Before stating the second part of \Cref{thm:A}, we explain how the curve condition and the condition on the sets $\ospace_{\pm \pm}$ is extended to the non-simply connected case. Suppose that $(\am, \ametric)$ is an $\so(3)$-symmetric Lorentzian manifold such that the principal orbit type is $\sph^2$ or $\R \pp^2$. By an argument analogous to the proof of the second part of \Cref{thm:Lorentzian_classification}, there exists a smooth function $r \colon \interior(\ospace)\to \R_{>0}$ such that every point of $\am$ has a neighborhood of the form $U \times \sph^2$ or $U \times \R \pp^2$ for some $U \sub \R^2$ and the metric takes the corresponding warped product form
\begin{align*}
    g|_{U \times \sph^2} = g_U + r^2 \smetric, \quad \text{or} \quad g|_{U \times \R \pp^2} = g_U + r^2 g_{\R \pp^2},
\end{align*}
where $g_U$ is a Lorentzian metric on $U$ and $g_{\R \pp^2}$ is the metric on $\R \pp^2$ obtained by taking the quotient of $(\sph^2, \smetric)$ by the antipodal map. By restricting the neighborhood $U$ if necessary, it follows from \Cref{thm:Birkhoff_local} that the neighborhood $U \times \sph^2$ or $U \times \R\pp^2$ is isometric to a subset of one of the Schwarzschild spacetimes $(\sm,\sg)$ or the $\R\pp^2$ Schwarzschild spacetimes $(\smp,\sgp)$. In terms of the associated Hawking mass $\smass$ of $\sm$, we define the 1-forms
\begin{align*}
    \omega_t = \frac{\hodge dr}{1-\frac{2\smass}{r}}, \quad \omega_u = \frac{\hodge dr + dr}{1-\frac{2\smass}{r}}, \quad \text{and} \quad \omega_v = \frac{\hodge dr - dr}{1-\frac{2\smass}{r}}
\end{align*}
in each connected component $\mathcal{K}_i$ of of the set $\set{r \neq 2\smass}$. Moreover, we define the regions
\begin{align*}
    \ospace_{\pm \pm} = \set*{p \in \bigcup_i \mathcal{K}_i  \biggm| \mp \omega_v^\sharp|_p r > 0 \text{ and } \mp \omega_u^\sharp|_p r > 0}
\end{align*}
in analogy to the simply connected case. Finally, we say that the manifold $(\am,\ametric)$ satisfies the Curve condition if we have $\int_\gamma \omega_t \neq 0$ for any smooth curve $\gamma \sub \mathcal{K}_i$ connecting two distinct points with the same value of $r$.

\begin{theorem}
    \label{thm:Birkhoff_global_non-simpy_connected}
    Let $(\am,\ametric)$ be an orientable or time-orientable 4-dimensional $\so(3)$-symmetric vacuum spacetime, i.e., $\so(3) \leq \isog(\am)$ and $\riccit(g) = 0$. If every orbit of $\so(3) \acts \am$ is at most 2-dimensional, there are no closed causal curves, $(\am, \ametric)$ satisfies the Curve condition and each $\ospace_{\pm\pm}$ is connected, then precisely one of the following statements holds.
    \begin{enumerate}
        \item Every orbit is diffeomorphic to $\sph^2$ or $\set{p}$, and $(\am,\ametric)$ can be obtained from one of the Schwarzschild spacetimes $(\sm,\sg)$ as follows. There exists an open subbundle $\mathcal{F}$ of $\amprinc$ over a submanifold $\basem \sub \ospace$ of the orbit space $\ospace$ and a collection $\set{(X_\al, Y_\al)}_{\al \in A}$ of pairs of 1-dimensional submanifolds of $\ospace$ (with a possibly non-empty manifold boundary) whose union is the topological boundary $\del \basem$ of $\basem \sub \ospace$, such that $\am$ is isometric to $\mathcal{F}_{\basem,F}$, where $F\colon \mathcal{F}_{X_\al} \to \mathcal{F}_{Y_\al}$ acts as either the identity or the antipodal map on each fiber (and extends as the identity on the possible fixed points, in which case the map on the fibers is the identity). 
        \item Every orbit is diffeomorphic to $\R\pp^2$, and $(\am,\ametric)$ can be obtained from one of the $\R\pp^2$ Schwarzschild spacetimes $(\smp,\sgp)$ as above.
        \item There are both $\sph^2$ and $\R\pp^2$-orbits, and $(\am,\ametric)$ can be obtained from the $\R\pp^3$ geon as above with the exception that the maps $F \colon \mathcal{F}_{X_\al} \to \mathcal{F}_{Y_\al}$ extend as the identity on any $\R\pp^2$-orbits.
    \end{enumerate}
\end{theorem}

\begin{remark}
    We note that by \Cref{lem:non-orientability_of_twisted_models}, the local orbit structures with $\R\pp^2$-orbits occupying a 3-dimensional submanifold are orientable, so the $\R\pp^3$ geon spacetime is indeed orientable.
\end{remark}

\begin{proof}
    We start with the case where each orbit is $\sph^2$. It follows that the orbit space $\ospace$ is a 2-dimensional manifold with boundary components corresponding to the connected components of the fixed point set $\Gamma$. Moreover, $\amprinc$ is an $\sph^2$-bundle over $\interior(\ospace)$. For each connected component $\mathcal{K}_i$ of $\set{r \neq 2\smass}  \sub \ospace$, consider a spine of $\mathcal{K}_i$, i.e., a collection $\set{Z^\al_i}_{\al \in A_i}$ of 1-dimensional submanifolds of $\mathcal{K}_i$ such that $\mathcal{K}_i \setminus \cup_{\al \in A_i} Z^\al_i$ is simply connected. If $\pi \colon \am \to \ospace$ denotes the projection, the open submanifold $\mathcal{N}_i = \pi^{-1}(\mathcal{K}_i \setminus \cup_{\al \in A_i} Z^\al_i) \sub \am$ is simply connected. Hence, it follows from \Cref{thm:Birkhoff_global} that there exists an isometry $h \colon \cup_i \mathcal{N}_i \to \sm$ for some $\smass \in \R$. The orbit space $\ospace_{h(\cup_i\mathcal{N}_i)}$ of $h(\cup_i\mathcal{N}_i)$ has two boundary components corresponding to each $Z^\al_i$, and we denote them by $X^\al_i$ and $Y^\al_i$. Since every self-diffeomorphism of $\sph^2$ is either the antipodal map or the identity up to an isotopy, it follows that $\cup_i \mathcal{K}_i$ is obtained from $h(\cup_i\mathcal{N}_i)$ by gluing along the boundary curves $X^\al_i, Y^\al_i \sub \ospace_{h(\cup_i \mathcal{N}_i)}$ by a map that acts as either the identity or the antipodal map on the spheres. Extending the isometry to the set $\set{r = 2\smass}$ by \Cref{thm:Birkhoff_local} then implies the result.

    If every orbit is $\R\pp^2$, it follows that $\am$ has a double cover $\am^{\sph^2}$ where every orbit is $\sph^2$, and $\am = \am^{\sph^2}/A$ is obtained from $\am^{\sph^2}$ by identifying the antipodal points in each orbit. By the previous part, $\am^{\sph^2}$ can be obtained by gluing an open submanifold of one of the Schwarzschild spacetimes $(\sm,\sg)$, so it follows that $\am$ is obtained by gluing one of the $\R\pp^2$ Schwarzschild spacetimes $(\smp,\sgp)$.

    To rule out any isolated $\R\pp^2$-orbits, we first note that there does not exist a time-orientation on the local orbit structures $\so(3) \times_{\oo(2)} \ball^2$, where $\oo(2)$ acts on $\ball^2$ by the representation $\rho_-$. Indeed, $\so(3) \times_{\oo(2)} \ball^2$ is diffeomorphic to a vector bundle over $\R\pp^2$ with 2-dimensional vertical tangent spaces $V_p$ for each $p \in \R\pp^2$. The isotropy representation of $\oo(2)$ splits as the direct sum of the adjoint representation on $T_p \R\pp^2$ and the representation $\rho_-$ on $V_p$, and both representations are irreducible. Moreover, the local orbit structures with isolated $\R\pp^2$-orbits are non-orientable by \Cref{lem:non-orientability_of_twisted_models}.

    If there are both $\sph^2$ and $\R\pp^2$-orbits, it thus follows that every point $p \in \am$ with $\orb_p \approx \R\pp^2$ has a neighborhood $U$ that is equivariantly diffeomorphic to $\so(3) \times_{\oo(2)} \ball^2$, where $\oo(2)$ acts on $\ball^2$ by the representation $\rho_R$. Since $\rho_R$ extends the trivial representation $\trivrep$ of the subgroup $\so(2) \unlhd \oo(2) \cong \so(2) \rtimes \Z_2$, it follows that $U$ admits the alternative description $U \approx \sph^2 \times_{Z_2} \ball^2$, where $\Z_2$ acts on $\sph^2$ by the antipodal map and on $\ball^2$ by the reflection across an axis. If $\pi \colon \sph^2 \times \ball^2 \to U$ denotes the associated projection, the metric $\pi^*(\ametric|_U)$ satisfies the assumptions of the global Birkhoff theorem (\Cref{thm:Birkhoff_global}), so there exists an isometry $h \colon \ball^2 \times \sph^2 \to \sm$ for some $\smass \in \R$. Moreover, since $\Z_2$ acts on the orbit space of $\ball^2 \times \sph^2$ by isometries, the same is true of $h(\ball^2 \times \sph^2) \sub \sm$.

    It is not hard to see that every such $\Z_2$-action in an open subset of the orbit space $\ospace_\smass$ of a Schwarzschild spacetime $(\sm,\sg)$ is one of the maps $\mathcal{R}$, $\mathcal{R}_T$, $\mathcal{R}_-$ or $\mathcal{R}_{t_0}$ defined as follows.
    \begin{itemize}
        \item For $\smass > 0$, the maps $\mathcal{R}$, $\mathcal{R}_T$ and $\mathcal{R}_-$ from $\ospace_\smass$ to $\ospace_\smass$ are defined by
            \begin{align*}
                \mathcal{R}(T,R) = (T,-R), \qquad \mathcal{R}_T(T,R) = (-T,-R), \qquad \mathcal{R}_-(T,R) = (-T,-R),
            \end{align*}
        where $(T,R)$ are the coordinates from \Cref{ssec:simply_connected_vacuum_spacetimes}.
    \item For any $\smass \leq 0$ and $t_0 \in \R$, the map $\mathcal{R}_{t_0} \colon \ospace_\smass \to \ospace_\smass$ is defined by $\mathcal{R}_{t_0}(t,r) = (-(t+t_0),r)$.
    \item For any $\smass > 0$, we denote by $\overline{\ospace}_\smass$ any of the four coordinate regions $\set{\pm T > 0, \pm R >0}$ of $\ospace_\smass$ that are covered by the $(t,r)$ coordinates. The corresponding maps $\mathcal{R}_{t_0} \colon \overline{\ospace}_\smass \to \overline{\ospace}_\smass$ are defined by $\mathcal{R}_{t_0}(t,r) = (-(t+t_0),r)$.
    \end{itemize}
    Of all these maps, only the map $\mathcal{R}$ produces quotients without closed causal curves. We thus conclude that $\smass>0$ and $U$ is isometric to an open subset of one of the $\R\pp^3$ geons $(\rpgm,\rpgg)$. Since the submanifold $\amprinc \sub \am$ only has $\sph^2$-orbits, the conclusion of the theorem follows from the discussion above.
\end{proof}

\section{Local version of Birkhoff's theorem in terms of Killing fields}
\label{sec:Local_version_of_Birkhoffs_theorem}
In this section we prove \Cref{thm:A1} from the introduction. By \Cref{thm:Birkhoff_local}, it suffices to show that outside of a 1-dimensional submanifold corresponding to the center of the symmetry, every $p \in \am$ has a neighborhood of the form $U \times S$, where $U \sub \R^2$ and $S \sub \sph^2$ are open subsets and the metric can be written in the spherically symmetric form $g_{U \times S} = g_U + r^2 \smetric$. We start in \Cref{ssec:Isotropy_representations_of_Lie_algebras} by translating the picture of isometric Lie group actions from \Cref{ssec:Spherically_symmetric_Lorentzian_4-manifolds} to an infinitesimal form in terms of Killing fields. The standard reference for this material is \cite[Chapter VI.3]{Kobayashi_Foundations_1963}, but we provide short proofs for all the results that we need. \Cref{thm:A1} is then proven in \Cref{ssec:Proof_of_the_local_Birkhoff_theorem}.

\subsection{Isotropy representations}
\label{ssec:Isotropy_representations_of_Lie_algebras}
For the remainder of this section, we consider a general smooth Lorentzian manifold $(\am, \ametric)$. We denote the Lie algebra of Killing fields of $(\am, \ametric)$ by $\kfields(\am)$, and we consider a Lie subalgebra $\skfields \sub \kfields(\am)$. For each point $p \in \am$, we define the \emph{evaluation map} $\ev_p \colon \skfields \to T_p\am$ by $\ev_p(X) = X|_p$. Moreover, we write $\skfields_p = \img(\ev_p) \sub T_p \am$ for the Lie algebra of Killing fields in $\skfields$ evaluated at $p \in \am$. Finally, we denote by $\ialg_p = \ker(\ev_p) \sub \skfields_p$ the \emph{isotropy subalgebra} of Killing fields in $\skfields$ vanishing at $p$. If the Lie algebra $\skfields$ generates a Lie group action $\ag \acts \am$, the Lie subalgebra $\ialg_p \sub \skfields$ is the Lie algebra of the isotropy subgroup $H = \ag_p \sub \ag$.

In order to formulate an infinitesimal version of the adjoint action $\ag_p \acts T_p \orb_p$ of the isotropy group $\ag_p$ on the tangent space $T_p\orb_p$ of the orbit $\orb_p$, we start by noting that if $X$ is a smooth vector field on $\am$, then the (1,1)-tensor $\grad X$ defines a linear map in $\en(T_p \am)$ by $Y \mapsto \grad_Y X$. 

\begin{lemma}
    \label{lem:local_isotropy_lemma}
    Let $(\am, \ametric)$ be a smooth Lorentzian manifold and suppose that $X$ is a smooth Killing field on $\am$. Then for any $p \in \am$, the map $\grad X|_p \in \en(T_p \am)$ satisfies $\grad X|_p \in \sol(T_p \am, g|_p)$, i.e., $g|_p(\grad X|_p Y, Z) = -g|_p(Y, \grad X|_p Z)$ for all $Y,Z \in T_p \am$. Moreover, if $Y$ is a smooth Killing field on $\am$, then the linear maps $\grad X|_p, \grad Y|_p \in \en(T_p \am)$ satisfy $$[\grad X|_p, \grad Y|_p] = \grad [X,Y]|_p + R(X|_p,\cdot)Y|_p,$$ where $[\cdot,\cdot]$ is the commutator of the endomorphisms and $R \in \en(T_p \am)$ is the curvature endomorphism.
\end{lemma}

\begin{proof}
    It follows directly from the Killing equation that $g|_p(\grad X|_p Y, Z) = -g|_p(Y, \grad X|_p Z)$ for all $Y,Z \in T_p \am$, and the equation $[\grad X|_p, \grad Y|_p] = \grad [X,Y]|_p + R(X|_p,\cdot)Y|_p$ follows by acting on $\nabla_X Y - \nabla_Y X = [X,Y]$ by $\nabla$.
\end{proof}

In particular, \Cref{lem:local_isotropy_lemma} implies that the map $\locisorep \colon \ialg_p \to \en(T_p \am)$ defined by $\locisorep(X) = \grad \ev_p X$ is a Lie algebra representation of $\ialg_p$ taking values in $\sol(T_p \am, g|_p)$ for every $p \in \am$, and we call $\locisorep$ the \emph{isotropy representation}. In order to keep the notation simple, we do not write the base point $p$ as a subscript to $\locisorep$ but rather make sure that this is clear from the context.

\begin{lemma}
    \label{lem:slice_representation_lemma}
    Let $(\am, \ametric)$ be a smooth Lorentzian manifold and let $\locisorep$ be the isotropy representation of $\ialg_p$ for some $p \in \am$. The subspace $\ev_p(\skfields)$ is invariant under $\locisorep$, and if it is of a definite signature, then the normal space $N_p \coloneqq \ev_p(\skfields)^\perp$ is also invariant. In that case, the representation $\locisorep$ splits as a corresponding direct sum $\locisorep = \orbrep \oplus \slicerep$ on $T_p \am = \ev_p(\skfields) \oplus N_p$, where $\orbrep$ is the adjoint action of $\ialg_p$ on $\ev_p(\skfields)$ and $\slicerep$ is a representation of $\ialg_p$ on $N_p \sub T_p \am$.
\end{lemma}
\begin{proof}
    For any $X \in \ev_p(\skfields)$ and $Y \in \ialg_p$, we have
    \begin{align*}
        \locisorep(y) X = \grad_X \ev_p(Y) = \grad_{\ev_p(Y)} X + [X,\ev_p(Y)] = [X, \ev_p(Y)] \in \ev_p(\skfields),
    \end{align*}
    so $\locisorep$ leaves $\ev_p(\skfields)$ invariant and acts on it by the adjoint action. If $\ev_p(\skfields)$ has a definite signature and $Z \in \ev_p(\skfields)^\perp$, it follows from the Killing equation that
    \begin{align*}
        \ametric(\nabla_Z Y, X) = -g(Z,\nabla_X Y) = 0,
    \end{align*}
    where we used the fact that $\locisorep (\ev_p(\skfields)) \sub \ev_p(\skfields)$. Hence, we obtain $\locisorep (\ev_p(\skfields)^\perp) \sub \ev_p(\skfields)^\perp$.
\end{proof}

We call $\orbrep$ the \emph{orbit representation} and $\slicerep$ the \emph{slice representation} in analogy to the situation with group actions in the tube theorem (\Cref{thm:Tube_Theorem}). However, we remark that even if $\skfields$ generates a group action $\ag \acts \am$, the isotropy subalgebras $\ialg_p$ and the slice representations $\slicerep$ are not enough to encode the orbit structure of the action. Indeed, any isotropy groups $K,H \sub G$ with the same universal cover have the same Lie algebra.

Finally, we make the following simple observation that allows us to relate the isotropy subalgebras at different points of $\am$.

\begin{lemma}
    \label{lem:Jacobi_lemma} Let $(\am, \ametric)$ be a Lorentzian manifold. If $X$ is a Killing field on $\am$ and $\gamma \colon [0,1] \to \am$ is a geodesic, then the vector field $X|_\gamma$ along $\gamma$ is a Jacobi field.
\end{lemma}
\begin{proof}
    Let $\Phi^X$ be the flow of $X$ restricted to a neighborhood of $\gamma$ and define $\Gamma(t,s) = \Phi^X_s(\gamma(t))$. Since the flow $\Phi^X$ is a one-parameter family of isometries, $\Gamma$ is a one-parameter family of geodesics, and the result follows from $\frac{d}{ds}\Gamma(t,s)|_{s=0} = X(t)$.
\end{proof}
In particular, $X|_{\gamma}$ satisfies the second order equation $D_t^2 X + R(X,\dot{\gamma})\dot{\gamma} = 0$, whose solution is uniquely determined by $X(0)$ and $\nabla_{\dot{\gamma}}X(0)$.

\subsection{Proof of the local Birkhoff theorem}
\label{ssec:Proof_of_the_local_Birkhoff_theorem}
Before proceeding to the proof of \Cref{thm:A1}, we remark that the Lie algebra $\sol(3)$ is simple and hence all of its representations are completely reducible. Up to dimension three, all the irreducible representations are obtained from the representations $\rho_\ell$ of $\so(3)$ in \Cref{ssec:Local_classification_of_SO(3)-actions} by differentiating in the usual way, and we denote them by $\varrho_\ell$. In particular, the irreducible real representations of dimension at most three are the 3-dimensional representation $\varrho_1$ and the 1-dimensional trivial representation $\varrho_0$.

The proof of \Cref{thm:A1} is based on repeated applications of Frobenius' theorem, and towards that end we define a distribution $\kdist$ in $T\am$ by $\kdist_p = \vspan(\ev_p(\skfields))$, where $\skfields \sub \kfields(\am)$ is the Lie subalgebra isomorphic to $\sol(3)$.

\begin{theorem}
    \label{thm:Birkhoff_local_Lie_algebra}
    Suppose that $(\am, \ametric)$ is a 4-dimensional vacuum spacetime, i.e., $\riccit(\ametric)=0$. If the Lie algebra $\kfields(\am)$ of Killing fields of $(\am,\ametric)$ contains a Lie subalgebra $\skfields$ isomorphic to $\sol(3)$ and at every point of $\am$ we have $\dim( \vspan (\skfields) ) \leq 2$, then $(\am,\ametric)$ is locally isometric to one of the Schwarzschild spacetimes $(\sm,\sg)$ for some $\smass \in \R$.
\end{theorem}
\begin{proof}
    \emph{$\dim(\kdist) = 2$ outside of a 1-dimensional submanifold:}
    We start by noting that the set of points $p \in \am$ with $\dim(\kdist_p) = 1$ is empty. Indeed, we have that $\dim(\kdist_p) + \dim(\ialg_p) = \dim(\sol(3))$, which implies that $\dim(\ialg_p) = 2$ if $\dim(\kdist_p) = 1$. But since $\skfields \cong \sol(3)$ contains no two-dimensional subalgebras, this is a contradiction.

    The set $\Gamma = \set{p \in \am \mid \dim(\kdist_p) = 0}$ is a union of smooth submanifolds \cite[Proposition 5.6.5]{Petersen_Riemannian_2016}, and we proceed to showing that $\dim(\Gamma) \leq 1$. If $\Gamma \neq \emptyset$, pick a point $p \in \Gamma$ and consider the isotropy representation $\locisorep$ of $\ialg_p \cong \sol(3)$. Since every Killing field in $\skfields$ vanishes on $\Gamma$, we have that $\locisorep(T_p \Gamma) \sub T_p\Gamma$ and $\locisorep|_{T_p \Gamma} = 0$. Since $\locisorep$ is completely reducible, there exists a complementary subspace $N_p \sub T_p \am$ and a representation $\varrho_N$ of $\ialg_p \cong \sol(3)$ on $N_p$ such that $\locisorep = 0 \oplus \varrho_N$. If $\dim(N_p) \neq 3$, it follows from dimensional reasons that $\varrho_N = 0$. But this implies that $\ev_p(\xi) = 0$ and $\nabla \ev_p(\xi)$ for all $\xi \in \ialg_p$, so we have $\ev_q(\xi) = 0$ for all $q \in \am$ by \Cref{lem:Jacobi_lemma}. This contradicts the fact that $\skfields \cong \sol(3)$, so we must have that $\dim(\Gamma) = 1$.

    \smallskip \noindent
    \emph{The metric can be written in spherically symmetric form:}
    The distribution $\kdist$ is spanned by Killing fields satisfying the commutation relations of a Lie algebra, so it is involutive. It follows from Frobenius' theorem that $\am \setminus \Gamma$ is foliated by 2-dimensional integral manifolds of $\kdist$. Moreover, since the Killing fields in $\skfields$ restrict to Killing fields of each leaf of the foliation, it follows that each leaf is a maximally symmetric 2-manifold with positive-definite Killing form, i.e., a subset of the 2-sphere $\sph^2_r$ for some area-radius $r>0$ depending on the leaf. 

    In particular, each $\kdist_p$ is Riemannian, so we can define the normal distribution $\mathcal{N}$ by $\mathcal{N}_p = \kdist_p^\perp$. We proceed to showing that $\mathcal{N}$ is integrable. Denote the spaces of sections of $\kdist$ and $\mathcal{N}$ by $\sect(\kdist)$ and $\sect(\mathcal{N})$, respectively. It suffices to show that $\ametric([X,Y],Z) = 0$ for all $X,Y \in \sect(\mathcal{N})$ and all $Z \in \sect(\kdist)$. Towards this end, let $\pi \colon T \am \to \kdist$ be the projection onto $\kdist$ and define a bilinear map $\widetilde{F} \colon \sect(\mathcal{N}) \oplus \sect(\mathcal{N}) \to \sect(\kdist)$ by $\widetilde{F}(X,Y) = \pi([X,Y])$. Alternatively, we can view $\widetilde{F}$ as a linear map $\widetilde{F} \colon \sect( \Lambda^2 \mathcal{N}) \to \sect(\kdist)$, where $\Lambda^2 \mathcal{N}$ is the space of alternating two tensors of $\mathcal{N}$. We observe that for all $f \in C^\infty(\am)$ and all $X \we Y \in \sect(\Lambda^2 \mathcal{N})$ we have
    \begin{align*}
        \widetilde{F}(f(X \we Y)) = \pi([fX,Y]) = \pi(f[X,Y] + (Yf)X) = f\pi([X,Y]) = f \widetilde{F}(X \we Y),
    \end{align*}
    so $\widetilde{F}$ defines a bundle map $F \colon \Lambda^2 \mathcal{N} \to \kdist$. To show that $\mathcal{N}$ is integrable, it suffices to show that $F=0$.

    Fix $p \in \am$ such that $\dim(\kdist_p) = 2$. We proceed to showing that $F=0$ by showing that it intertwines a trivial and a nontrivial representation of $\ialg_p$. Let $\xi \in \skfields$ be a Killing field vanishing at $p$ and denote the local flow of $\xi$ in a neighborhood of $p$ by $\Xi$. We have that $\Xi^s(p)=p$, and it follows from the naturality of Lie derivatives that
    \begin{align*}
        \Xi^s_*[X,Y] = [\Xi^s_* X, \Xi^s_* Y]
    \end{align*}
    for all $X,Y \in \sect(\mathcal{N})$ in a neighborhood of $p$. By taking derivatives at $s=0$, we see that
    \begin{align*}
        F \circ \slicerep^{\we2} = \orbrep,
    \end{align*}
    where $\orbrep$ is the faithful orbit representation of $\ialg_p$ on $\kdist_p$ and $\slicerep^{\we 2}$ is the representation of $\ialg_p$ on $\Lambda^2\mathcal{N}_p$ defined in terms of the slice representation $\slicerep$ as $\slicerep^{\we 2} X \we Y = (\slicerep X) \we Y + X \we (\slicerep Y)$. 

    We show that $\slicerep^{\we 2} = 0$. The claim is clear if $\slicerep = 0$, so assume otherwise. Let $\set{E_0,E_1}$ be an orthonormal basis of the Lorentzian vector space $\mathcal{N}_p$. We have that $\sol(\mathcal{N}_p, \ametric|_{\mathcal{N}_p}) \cong \sol(1,1)$ is generated by the matrix $A = \begin{bsmallmatrix} 0 & 1 \\ 1 & 0 \end{bsmallmatrix}$ in this basis, so it follows \Cref{lem:local_isotropy_lemma} that $\slicerep(\lambda \xi) = \lambda A$ for any generator $\xi$ of $\ialg_p$ and any $\lambda \in \R$. Moreover, we have that $\Lambda^2\mathcal{N}_p = \vspan \set{E_0 \we E_1}$, $A E_0 = E_1$, and $A E_1 = E_0$. Hence, the claim follows from
    \begin{align*}
        \slicerep^{\we 2}(\xi)E_0 \we E_1 = (AE_0) \we E_1 + E_0 \we (A E_1) = E_0 \we E_0 + E_1 \we E_1 = 0.
    \end{align*}

    We have thus showed that the distributions $\kdist$ and $\mathcal{N} = \kdist^\perp$ are both integrable, so it follows from Frobenius' theorem and the fact that the integral manifolds of $\kdist$ are locally two-spheres that there exist local flat coordinates $(x^0,x^1,\theta,\varphi)$ for $(\kdist,\mathcal{N})$ such that the metric takes the form
    \begin{align*}
        \ametric = h_{\al\be} dx^\al dx^\be + r^2\smetric,
    \end{align*}
    where the coefficients $h_{\al \be}$ and $r$ are smooth functions on $\am$. By taking Lie derivatives of $g$ with respect to the Killing fields in $\skfields$, we see that the functions $h_{\al \be}$ and $r$ are independent of the coordinates $(\theta,\varphi)$.

    \smallskip \noindent
    \emph{$(\am,\ametric)$ is locally isometric to $(\sm,\sg)$:}
    It follows from \Cref{thm:Birkhoff_local} that every point in $\am \setminus \Gamma$ has a neighborhood that is isometric to an open subset of $(\sm,\sg)$ for some $\smass \in \R$, so it suffices to assume that $\Gamma \neq 0$ and consider a point $p \in \Gamma$. Let $(p_i)$ be a sequence of points in $\am \setminus \Gamma$ such that $p_i \to p$ and choose a neighborhood $U_i$ of each $p_i$ such that $U_i$ is isometric to a subset of $(\am_{\smass_i}, \ametric_{\smass_i})$. Denote the point of $\sm$ corresponding to $p_i$ by $q_i$. Since all the Killing fields in $\skfields$ vanish at $p$, it follows that $r(q_i) \to 0$. However, the Kretschmann scalar $K$ stays bounded along $(q_i)$ since the manifold $(\am,\ametric)$ is smooth in a neighborhood of $p$, so we must have $\smass = 0$. It follows that the Cotton tensor $C$ of $(\am,\ametric)$ satisfies $C = 0$ in $\am \setminus \Gamma$, and since $\Gamma$ is a submanifold of positive codimension, we have that $C = 0$ in $\am$. It thus follows that $\ametric$ is locally conformally flat. Hence, there exists a neighborhood $U$ of $p$ such that $g|_U = e^\phi g_{\R^{1+3}}$ for some smooth function $\phi$. However, it follows from \Cref{thm:Birkhoff_local} that $\phi = 0$ in $U \setminus \Gamma$, so we get $\phi = 0$ on $\Gamma$.

\end{proof}

%% file: figs/RP3-geon_inkscape.tex
\begingroup%
  \makeatletter%
  \providecommand\color[2][]{%
    \errmessage{(Inkscape) Color is used for the text in Inkscape, but the package 'color.sty' is not loaded}%
    \renewcommand\color[2][]{}%
  }%
  \providecommand\transparent[1]{%
    \errmessage{(Inkscape) Transparency is used (non-zero) for the text in Inkscape, but the package 'transparent.sty' is not loaded}%
    \renewcommand\transparent[1]{}%
  }%
  \providecommand\rotatebox[2]{#2}%
  \newcommand*\fsize{\dimexpr\f@size pt\relax}%
  \newcommand*\lineheight[1]{\fontsize{\fsize}{#1\fsize}\selectfont}%
  \ifx\svgwidth\undefined%
    \setlength{\unitlength}{340.64957266bp}%
    \ifx\svgscale\undefined%
      \relax%
    \else%
      \setlength{\unitlength}{\unitlength * \real{\svgscale}}%
    \fi%
  \else%
    \setlength{\unitlength}{\svgwidth}%
  \fi%
  \global\let\svgwidth\undefined%
  \global\let\svgscale\undefined%
  \makeatother%
  \begin{picture}(1,0.2807283)%
    \lineheight{1}%
    \setlength\tabcolsep{0pt}%
    \put(0,0){\includegraphics[width=\unitlength,page=1]{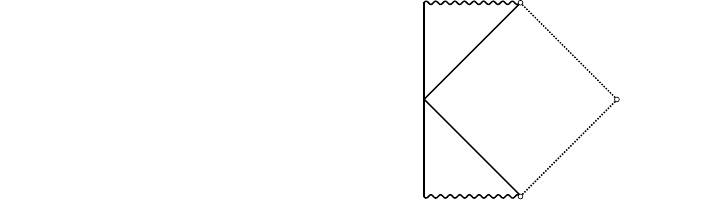}}%
    \put(0.54005794,0.2018023){\color[rgb]{0,0,0}\makebox(0,0)[lt]{\lineheight{1.25}\smash{\begin{tabular}[t]{l}$\R\pp^2$\end{tabular}}}}%
    \put(0.80204072,0.22036688){\color[rgb]{0,0,0}\makebox(0,0)[lt]{\lineheight{1.25}\smash{\begin{tabular}[t]{l}$\mathcal{I}^+$\end{tabular}}}}%
    \put(0.80255013,0.046642){\color[rgb]{0,0,0}\makebox(0,0)[lt]{\lineheight{1.25}\smash{\begin{tabular}[t]{l}$\mathcal{I}^-$\end{tabular}}}}%
    \put(0.66659734,0.18222485){\color[rgb]{0,0,0}\makebox(0,0)[lt]{\lineheight{1.25}\smash{\begin{tabular}[t]{l}$\mathcal{H}^+$\end{tabular}}}}%
    \put(0.66531358,0.08196725){\color[rgb]{0,0,0}\makebox(0,0)[lt]{\lineheight{1.25}\smash{\begin{tabular}[t]{l}$\mathcal{H}^-$\end{tabular}}}}%
    \put(0,0){\includegraphics[width=\unitlength,page=2]{RP3-geon.pdf}}%
    \put(0.05640932,0.12444305){\color[rgb]{0,0,0}\makebox(0,0)[lt]{\lineheight{1.25}\smash{\begin{tabular}[t]{l}$\mathcal{H}^+$\end{tabular}}}}%
    \put(0.31229079,0.12432287){\color[rgb]{0,0,0}\makebox(0,0)[lt]{\lineheight{1.25}\smash{\begin{tabular}[t]{l}$\mathcal{H}^+$\end{tabular}}}}%
    \put(0,0){\includegraphics[width=\unitlength,page=3]{RP3-geon.pdf}}%
    \put(0.18199356,0.16802433){\color[rgb]{0,0,0}\makebox(0,0)[lt]{\lineheight{1.25}\smash{\begin{tabular}[t]{l}$\mathscr{B}_\smass$\end{tabular}}}}%
    \put(0.61829514,0.22845733){\color[rgb]{0,0,0}\makebox(0,0)[lt]{\lineheight{1.25}\smash{\begin{tabular}[t]{l}$\mathscr{B}_\smass$\end{tabular}}}}%
  \end{picture}%
\endgroup%

%% file: figs/failure_of_injectivity_inkscape.tex
\begingroup%
  \makeatletter%
  \providecommand\color[2][]{%
    \errmessage{(Inkscape) Color is used for the text in Inkscape, but the package 'color.sty' is not loaded}%
    \renewcommand\color[2][]{}%
  }%
  \providecommand\transparent[1]{%
    \errmessage{(Inkscape) Transparency is used (non-zero) for the text in Inkscape, but the package 'transparent.sty' is not loaded}%
    \renewcommand\transparent[1]{}%
  }%
  \providecommand\rotatebox[2]{#2}%
  \newcommand*\fsize{\dimexpr\f@size pt\relax}%
  \newcommand*\lineheight[1]{\fontsize{\fsize}{#1\fsize}\selectfont}%
  \ifx\svgwidth\undefined%
    \setlength{\unitlength}{385.63676969bp}%
    \ifx\svgscale\undefined%
      \relax%
    \else%
      \setlength{\unitlength}{\unitlength * \real{\svgscale}}%
    \fi%
  \else%
    \setlength{\unitlength}{\svgwidth}%
  \fi%
  \global\let\svgwidth\undefined%
  \global\let\svgscale\undefined%
  \makeatother%
  \begin{picture}(1,0.29459002)%
    \lineheight{1}%
    \setlength\tabcolsep{0pt}%
    \put(0,0){\includegraphics[width=\unitlength,page=1]{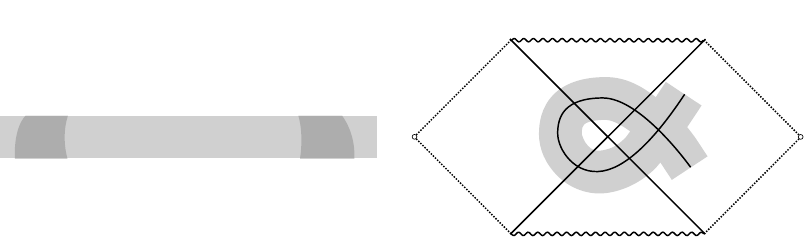}}%
    \put(0.04778026,0.1292785){\color[rgb]{0,0,0}\makebox(0,0)[lt]{\lineheight{1.25}\smash{\begin{tabular}[t]{l}I\end{tabular}}}}%
    \put(0.1350548,0.12927844){\color[rgb]{0,0,0}\makebox(0,0)[lt]{\lineheight{1.25}\smash{\begin{tabular}[t]{l}IV\end{tabular}}}}%
    \put(0,0){\includegraphics[width=\unitlength,page=2]{failure_of_injectivity.pdf}}%
    \put(0.87122682,0.12100671){\color[rgb]{0,0,0}\makebox(0,0)[lt]{\lineheight{1.25}\smash{\begin{tabular}[t]{l}I\end{tabular}}}}%
    \put(0.74790263,0.19692437){\color[rgb]{0,0,0}\makebox(0,0)[lt]{\lineheight{1.25}\smash{\begin{tabular}[t]{l}II\end{tabular}}}}%
    \put(0.74436402,0.0356361){\color[rgb]{0,0,0}\makebox(0,0)[lt]{\lineheight{1.25}\smash{\begin{tabular}[t]{l}IV\end{tabular}}}}%
    \put(0.62059544,0.11688105){\color[rgb]{0,0,0}\makebox(0,0)[lt]{\lineheight{1.25}\smash{\begin{tabular}[t]{l}III\end{tabular}}}}%
    \put(0.85697087,0.18538982){\color[rgb]{0,0,0}\makebox(0,0)[lt]{\lineheight{1.25}\smash{\begin{tabular}[t]{l}$\gamma$\end{tabular}}}}%
    \put(0.41244748,0.12949088){\color[rgb]{0,0,0}\makebox(0,0)[lt]{\lineheight{1.25}\smash{\begin{tabular}[t]{l}I\end{tabular}}}}%
    \put(0.31471957,0.1294639){\color[rgb]{0,0,0}\makebox(0,0)[lt]{\lineheight{1.25}\smash{\begin{tabular}[t]{l}II\end{tabular}}}}%
    \put(0.21430691,0.12922208){\color[rgb]{0,0,0}\makebox(0,0)[lt]{\lineheight{1.25}\smash{\begin{tabular}[t]{l}III\end{tabular}}}}%
    \put(0.72981847,0.27632523){\color[rgb]{0,0,0}\makebox(0,0)[lt]{\lineheight{1.25}\smash{\begin{tabular}[t]{l}$\sm$\end{tabular}}}}%
    \put(0.21063676,0.17634317){\color[rgb]{0,0,0}\makebox(0,0)[lt]{\lineheight{1.25}\smash{\begin{tabular}[t]{l}$\am_\gamma$\end{tabular}}}}%
  \end{picture}%
\endgroup%

%% file: figs/Monodromy_argument_inkscape.tex
\begingroup%
  \makeatletter%
  \providecommand\color[2][]{%
    \errmessage{(Inkscape) Color is used for the text in Inkscape, but the package 'color.sty' is not loaded}%
    \renewcommand\color[2][]{}%
  }%
  \providecommand\transparent[1]{%
    \errmessage{(Inkscape) Transparency is used (non-zero) for the text in Inkscape, but the package 'transparent.sty' is not loaded}%
    \renewcommand\transparent[1]{}%
  }%
  \providecommand\rotatebox[2]{#2}%
  \newcommand*\fsize{\dimexpr\f@size pt\relax}%
  \newcommand*\lineheight[1]{\fontsize{\fsize}{#1\fsize}\selectfont}%
  \ifx\svgwidth\undefined%
    \setlength{\unitlength}{253.34401288bp}%
    \ifx\svgscale\undefined%
      \relax%
    \else%
      \setlength{\unitlength}{\unitlength * \real{\svgscale}}%
    \fi%
  \else%
    \setlength{\unitlength}{\svgwidth}%
  \fi%
  \global\let\svgwidth\undefined%
  \global\let\svgscale\undefined%
  \makeatother%
  \begin{picture}(1,0.66532867)%
    \lineheight{1}%
    \setlength\tabcolsep{0pt}%
    \put(0,0){\includegraphics[width=\unitlength,page=1]{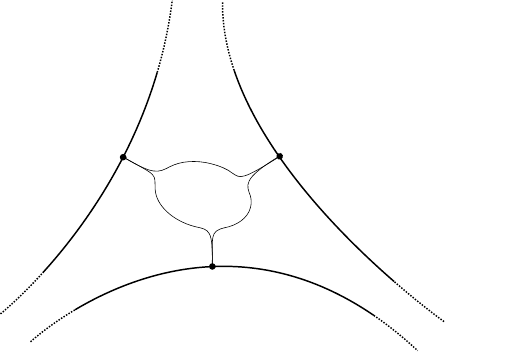}}%
    \put(0.17890097,0.37785691){\color[rgb]{0,0,0}\makebox(0,0)[lt]{\lineheight{1.25}\smash{\begin{tabular}[t]{l}$p_1$\end{tabular}}}}%
    \put(0.54627644,0.38331538){\color[rgb]{0,0,0}\makebox(0,0)[lt]{\lineheight{1.25}\smash{\begin{tabular}[t]{l}$p_2$\end{tabular}}}}%
    \put(0.39102216,0.11332116){\color[rgb]{0,0,0}\makebox(0,0)[lt]{\lineheight{1.25}\smash{\begin{tabular}[t]{l}$p_3$\end{tabular}}}}%
    \put(0.47424176,0.22545723){\color[rgb]{0,0,0}\makebox(0,0)[lt]{\lineheight{1.25}\smash{\begin{tabular}[t]{l}$\mathcal{C}_{2,3}$\end{tabular}}}}%
    \put(0.26709019,0.23201742){\color[rgb]{0,0,0}\makebox(0,0)[lt]{\lineheight{1.25}\smash{\begin{tabular}[t]{l}$\mathcal{C}_{3,1}$\end{tabular}}}}%
    \put(0.3531118,0.38293619){\color[rgb]{0,0,0}\makebox(0,0)[lt]{\lineheight{1.25}\smash{\begin{tabular}[t]{l}$\mathcal{C}_{1,2}$\end{tabular}}}}%
    \put(0.25463331,0.35999947){\color[rgb]{0,0,0}\makebox(0,0)[lt]{\lineheight{1.25}\smash{\begin{tabular}[t]{l}$\mathbb{B}_{1}$\end{tabular}}}}%
    \put(0.49780433,0.3184203){\color[rgb]{0,0,0}\makebox(0,0)[lt]{\lineheight{1.25}\smash{\begin{tabular}[t]{l}$\mathbb{B}_{2}$\end{tabular}}}}%
    \put(0.35307564,0.17717283){\color[rgb]{0,0,0}\makebox(0,0)[lt]{\lineheight{1.25}\smash{\begin{tabular}[t]{l}$\mathbb{B}_{3}$\end{tabular}}}}%
    \put(0.34324398,0.56142729){\color[rgb]{0,0,0}\makebox(0,0)[lt]{\lineheight{1.25}\smash{\begin{tabular}[t]{l}$\mathcal{S}_{1,2}$\end{tabular}}}}%
    \put(0.67406882,0.10996633){\color[rgb]{0,0,0}\makebox(0,0)[lt]{\lineheight{1.25}\smash{\begin{tabular}[t]{l}$\mathcal{S}_{2,3}$\end{tabular}}}}%
    \put(0.10715196,0.1225478){\color[rgb]{0,0,0}\makebox(0,0)[lt]{\lineheight{1.25}\smash{\begin{tabular}[t]{l}$\mathcal{S}_{3,1}$\end{tabular}}}}%
  \end{picture}%
\endgroup%

%% file: figs/Schwarzschild_in_Kruskal_coords_inkscape.tex
\begingroup%
  \makeatletter%
  \providecommand\color[2][]{%
    \errmessage{(Inkscape) Color is used for the text in Inkscape, but the package 'color.sty' is not loaded}%
    \renewcommand\color[2][]{}%
  }%
  \providecommand\transparent[1]{%
    \errmessage{(Inkscape) Transparency is used (non-zero) for the text in Inkscape, but the package 'transparent.sty' is not loaded}%
    \renewcommand\transparent[1]{}%
  }%
  \providecommand\rotatebox[2]{#2}%
  \newcommand*\fsize{\dimexpr\f@size pt\relax}%
  \newcommand*\lineheight[1]{\fontsize{\fsize}{#1\fsize}\selectfont}%
  \ifx\svgwidth\undefined%
    \setlength{\unitlength}{203.36952029bp}%
    \ifx\svgscale\undefined%
      \relax%
    \else%
      \setlength{\unitlength}{\unitlength * \real{\svgscale}}%
    \fi%
  \else%
    \setlength{\unitlength}{\svgwidth}%
  \fi%
  \global\let\svgwidth\undefined%
  \global\let\svgscale\undefined%
  \makeatother%
  \begin{picture}(1,0.51916945)%
    \lineheight{1}%
    \setlength\tabcolsep{0pt}%
    \put(0,0){\includegraphics[width=\unitlength,page=1]{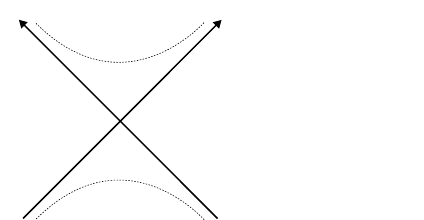}}%
    \put(0.26372563,0.30626051){\color[rgb]{0,0,0}\makebox(0,0)[lt]{\lineheight{1.25}\smash{\begin{tabular}[t]{l}$\mathrm{II}$\end{tabular}}}}%
    \put(0.51672824,0.2286634){\color[rgb]{0,0,0}\makebox(0,0)[lt]{\lineheight{1.25}\smash{\begin{tabular}[t]{l}$\mathrm{I}$\end{tabular}}}}%
    \put(0.00780235,0.22958527){\color[rgb]{0,0,0}\makebox(0,0)[lt]{\lineheight{1.25}\smash{\begin{tabular}[t]{l}$\mathrm{IV}$\end{tabular}}}}%
    \put(0.25571322,0.12716815){\color[rgb]{0,0,0}\makebox(0,0)[lt]{\lineheight{1.25}\smash{\begin{tabular}[t]{l}$\mathrm{III}$\end{tabular}}}}%
    \put(0.52758571,0.48484626){\color[rgb]{0,0,0}\makebox(0,0)[lt]{\lineheight{1.25}\smash{\begin{tabular}[t]{l}$V$\end{tabular}}}}%
    \put(-0.00204679,0.48488347){\color[rgb]{0,0,0}\makebox(0,0)[lt]{\lineheight{1.25}\smash{\begin{tabular}[t]{l}$U$\end{tabular}}}}%
    \put(0.41071954,0.3108953){\color[rgb]{0,0,0}\makebox(0,0)[lt]{\lineheight{1.25}\smash{\begin{tabular}[t]{l}$\underline{\mathcal{C}}_+$\end{tabular}}}}%
    \put(0.10742673,0.13016305){\color[rgb]{0,0,0}\makebox(0,0)[lt]{\lineheight{1.25}\smash{\begin{tabular}[t]{l}$\underline{\mathcal{C}}_-$\end{tabular}}}}%
    \put(0.41151774,0.12978862){\color[rgb]{0,0,0}\makebox(0,0)[lt]{\lineheight{1.25}\smash{\begin{tabular}[t]{l}$\mathcal{C}_-$\end{tabular}}}}%
    \put(0.10676135,0.30583663){\color[rgb]{0,0,0}\makebox(0,0)[lt]{\lineheight{1.25}\smash{\begin{tabular}[t]{l}$\mathcal{C}_+$\end{tabular}}}}%
  \end{picture}%
\endgroup%